\documentclass[titlepage,11pt,oneside,final]{article}
\usepackage{ifthen}
\newboolean{ElectronicVersion}
\setboolean{ElectronicVersion}{false}
\usepackage{graphics,color,colortbl}
\usepackage[hmargin=1.9cm,vmargin=1.9cm]{geometry} 
\usepackage[compact]{titlesec}
\usepackage{listings}
\usepackage{caption}
\usepackage{url}
\usepackage{setspace}
\usepackage{graphicx}
\graphicspath{{./}{Article_v2/}}
\usepackage[comma]{natbib}
\usepackage{bbm}
\usepackage{caption}
\usepackage{subcaption}
\usepackage{mathtools,amsmath,amsthm, amsfonts, amssymb,amstext}
\usepackage{appendix}
\usepackage{enumitem}
\usepackage{cases}
\usepackage{mathabx}
\usepackage{secdot}
\usepackage{accents}
\usepackage{booktabs}
\usepackage{threeparttable}
\usepackage{siunitx}
\usepackage{float}
\usepackage{algorithm}
\usepackage{algpseudocode} 
\usepackage{array}
\usepackage{multicol,multirow,arydshln}
\usepackage{epstopdf}
\usepackage{bbm,enumitem,bm}
\usepackage{booktabs,tabularx}
\usepackage{cases}
\usepackage{float}
\usepackage[colorlinks=true,citecolor=violet,linkcolor=violet,filecolor=violet]{hyperref}
\usepackage[nameinlink, noabbrev]{cleveref}
\usepackage{lscape,afterpage}
\bibpunct[, ]{(}{)}{,}{a}{}{,}%
\allowdisplaybreaks
\usepackage{adjustbox}
\usepackage{longtable}
\usepackage{color, colortbl}
\usepackage{xpatch}
\xapptocmd\normalsize{%
 \abovedisplayskip=5pt 
 \abovedisplayshortskip=5pt
 \belowdisplayskip=5pt
 \belowdisplayshortskip=5pt
 \belowcaptionskip=4pt
 \abovecaptionskip=4pt
}{}{}

\usepackage{xcolor}
\definecolor{LightCyan}{rgb}{0.88,1,1}
\definecolor{Gray}{gray}{0.9}
\definecolor{battleshipgrey}{rgb}{0.52, 0.52, 0.51}
\definecolor{lightgray}{gray}{0.95}
\definecolor{mint}{rgb}{0.24, 0.71, 0.54}
\usepackage{eurosym}

\newcommand{\mikele}[1]{{\color{black} #1}}
\newcommand{\blue}[1]{{\color{black} #1}}

\definecolor{darkorange}{rgb}{0.8, 0.4, 0.0}

\usepackage{xspace}
\newcommand{\prob}{MCPDP-TWAD\xspace}

\begin{document}
\providecommand{\rev}[1]{{\color{black}#1}}
\begin{center}
{\huge \mikele{A Multi-Compartment Pickup and Delivery Problem: Parallel and Reinforcement Learning-Guided ALNS Approach}}



\end{center}
\vspace{-2mm}

\begin{center}
\mbox{\large Mikele Gajda}$^{a, }$\footnote{Corresponding author. E-mail: mikele.gajda@unil.ch}\mbox{\large, Bissan Ghaddar}$^{b}$\mbox{\large, Olivier Gallay}$^a$\\[7pt]
{\small $^a$Department of Operations, Faculty of Business and Economics (HEC Lausanne), 1015 Lausanne, Switzerland}\\
{\small $^b$Ivey Business School, University of Western Ontario, London, Ontario N6G 0N1, Canada}
\vspace{2mm}
\end{center}


We introduce and investigate the Multi-Compartment Pickup and Delivery Problem with Time Windows and Alternative Destinations (\prob). Inspired by the growing popularity of omnichannel and multi-retail delivery systems, we consider a fleet of vehicles with a \blue{compartmentalized} capacity for serving multiple customer orders simultaneously. Each order consists of a collection of products, possibly with different pickup locations, and a set of potential delivery points with specific time windows for customer service. We provide a formal problem description formulated as a Mixed Integer Linear Programming (MILP) model, \mikele{derive valid inequalities and optimality-preserving reductions} to improve the model, and develop a Branch-and-Cut algorithm for exact solution attempts. Given the complexity of the problem and in order to tackle \blue{real-world scale} instances, \blue{we first} develop a \blue{sequential} Adaptive Large Neighborhood Search (sALNS) algorithm. \blue{To improve computational efficiency, we explore the potential of parallelization techniques, leading to the development of a parallel ALNS variant (pALNS). We additionally investigate Deep Reinforcement Learning (DRL) as a promising approach for improving solution quality, resulting in a Deep Reinforcement Learning Hyperheuristic (DRLH) specifically tailored for our problem. Finally, understanding the strengths and limitations of both extensions, we propose a \textcolor{black}{modular} metaheuristic framework (DRL-pALNS) that integrates parallelization and reinforcement learning capabilities and performs strongly in the reported experiments, in particular on the largest and most difficult instances, while offering potential for adaptation to other combinatorial optimization problems.} We construct an extensive set of instances that build upon the well-known CVRPLIB dataset, and \blue{conduct detailed} numerical experiments to assess the performance of the proposed solving approaches\textcolor{black}{, evaluating all heuristics under an equal-CPU-time budget (120\,s per run) across 250 instances spanning five scale categories (\textbf{a}--\textbf{e}, up to 95 customers); under equal CPU effort, DRL-pALNS reduces the mean objective relative to sALNS by 2.32\% overall and by 4.11\% on the largest category \textbf{e}, while delivering a $3.30\times$ wall-clock speedup.}

\vspace{10pt}

\vspace{-3pt}



\begin{spacing}{1.25}
\section{Introduction}\label{sec:intro}

This article introduces and investigates the Multi-Compartment Pickup and Delivery Problem with Time Windows and Alternative Destinations (\prob), an extension of the classical Pickup and Delivery Problem (PDP) with time windows (PDPTW) incorporating additional real-world constraints and considerations that arise in contemporary urban logistics. Specifically, \prob models operations involving multiple pickup locations (stores), customer-specific delivery points with associated time windows, and vehicles equipped with dedicated compartments. The \prob stands at the intersection of several well-studied optimization problems in transportation logistics. It shares similarities with the Multi-Compartment Vehicle Routing Problem (MCVRP) \citep{aerts2024b}, which deals with the distribution of multiple product types using vehicles with separated compartments. However, our formulation extends this concept by introducing the pickup aspect from multiple stores, incorporating elements of the Pickup and Delivery Problem with Time Windows (PDPTW) \citep{Ropke2009, Baldacci2011}, a widely studied variant of the VRP that considers time constraints for both pickup and delivery operations. Furthermore, the \prob adds a new layer of complexity by allowing customers to specify multiple potential delivery points, each with its own time window.
We consider a fleet of homogeneous vehicles, each equipped with a fixed number of compartments, operating from a central urban depot. Each compartment possesses a unique characteristic: it can only store products destined for a single customer at any given time, introducing a distinctive loading constraint not previously addressed in the literature. Customer orders consist of various products that may need to be collected from multiple stores, and each customer can specify several preferred delivery points (DPs) with associated time windows for receiving their orders.

The key features we introduce reflect current practice in modern urban logistics and distinguish the \prob from traditional PDPs. Unlike classical models, where each pickup-delivery pair is bound to a single location pair or follows a set sequence, here a multi-store pickup structure allows vehicles to retrieve parts of an order from different stores to fulfill a single customer's request. This added flexibility reflects the fact that, in many urban settings, products for one customer may be available across multiple locations (or micro-fulfillment hubs), or an order can be composed of products available at different shops. Additionally, this flexible delivery system enables customers to choose from multiple potential DPs, each with a preferred time window. This choice of location and time is important in dynamic urban environments, with the goal of accommodating location preferences based on time availability. A customer might need their deliveries at work during business hours, but then might prefer home delivery during evenings. Our delivery planning has the flexibility to keep up with these real-world patterns. Another relevant aspect that the \prob handles is the compartmentalized vehicle structure, where compartments are temporarily assigned to individual customers (as in Autonomous Mobile Parcel Lockers) rather than being dedicated to product types. This ensures order integrity, avoiding mixing products belonging to different customers.
By introducing these new elements, the proposed problem formulation better reflects the realities of modern delivery operations where businesses need to carefully manage orders while accommodating customer-specific preferences and service requirements.

\begin{figure}[h!]
    \centering
    \begin{minipage}{0.4\textwidth} 
        \centering
        \includegraphics[width=\linewidth]{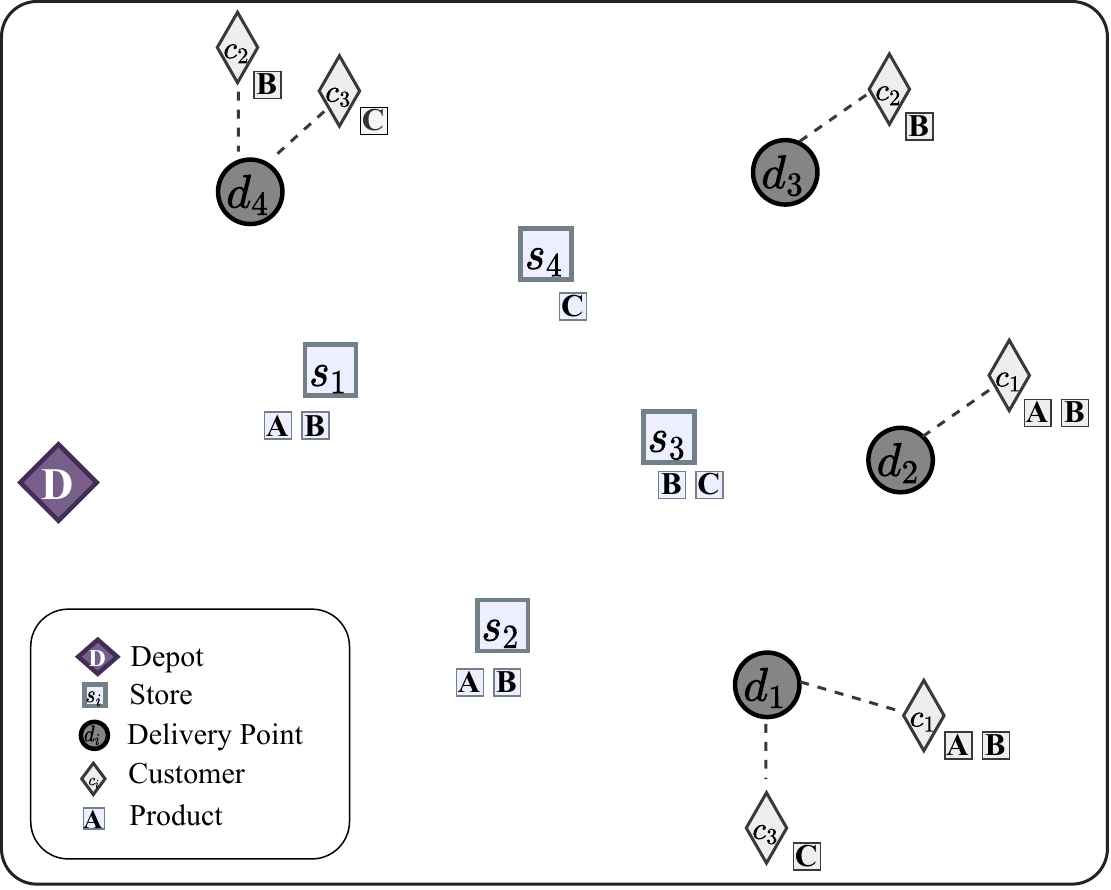} 
        \subcaption{Setting}\label{fig:pickup_intro_a}
    \end{minipage}\hspace{0.05\textwidth} 
    \begin{minipage}{0.4\textwidth} 
        \centering
        \includegraphics[width=\linewidth]{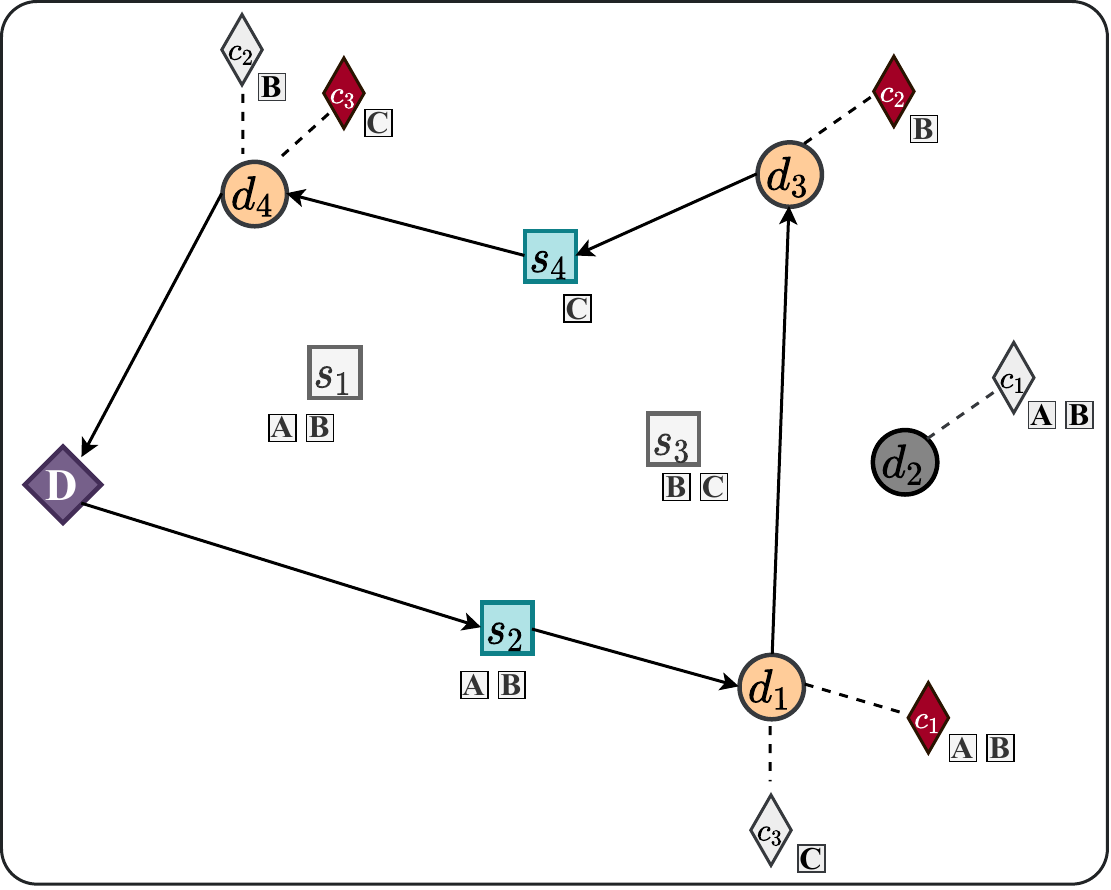} 
        \subcaption{Routing solution}\label{fig:pickup_intro_b}
    \end{minipage}
    \caption{\prob introductory and illustrative example.}
    \label{fig:pickup_intro}
\end{figure}

\Cref{fig:pickup_intro} illustrates a simple setting in which we can observe the main components that constitute our problem: central depot, stores with available products, delivery points, and customers with requested products and preferred delivery points. For simplicity, in this simple example, we are not considering time-windows that will be introduced more precisely in \Cref{sec:probdef}. In \Cref{fig:pickup_intro_a} we can observe how the four available stores have different combinations of products that can be picked up, and a choice must be made on where to pick up the needed products before delivery. Consider a single vehicle with two compartments that has to serve the three customers depicted. Customers $c_1$, $c_2$, and $c_3$ have respectively a list of products to be picked up and a list of delivery points acceptable as final destinations for their orders.
\Cref{fig:pickup_intro_b} displays a feasible solution for such a setting. Specifically, products for customers $c_1$ and $c_2$ are procured at store $s_2$. Then, $c_1$ is served from delivery point $d_1$ and $c_2$ from delivery point $d_3$. At this point of the route, the vehicle could reuse one of the empty compartments to serve another customer; \rev{therefore, a visit to $s_4$ allows it to load the items required to complete customer $c_3$'s order, which is then delivered at $d_4$.}

The practical relevance of \prob is evident in the context of urban e-commerce logistics. In dense urban areas, a growing number of retailers are adopting omnichannel distribution strategies \citep{hubnerDistributionSystemsOmnichannel2016, gao2022effect}, where traditional stores also act as dedicated e-commerce fulfillment centers within the city limits. In these situations, products are available for delivery based on their availability, potentially in multiple specialized stores. This leads to new complexities in the logistics operations that we address in this work.



\begin{figure}[h!]
    \centering
    \begin{minipage}{0.365\textwidth}
        \centering
        \includegraphics[width=\linewidth]{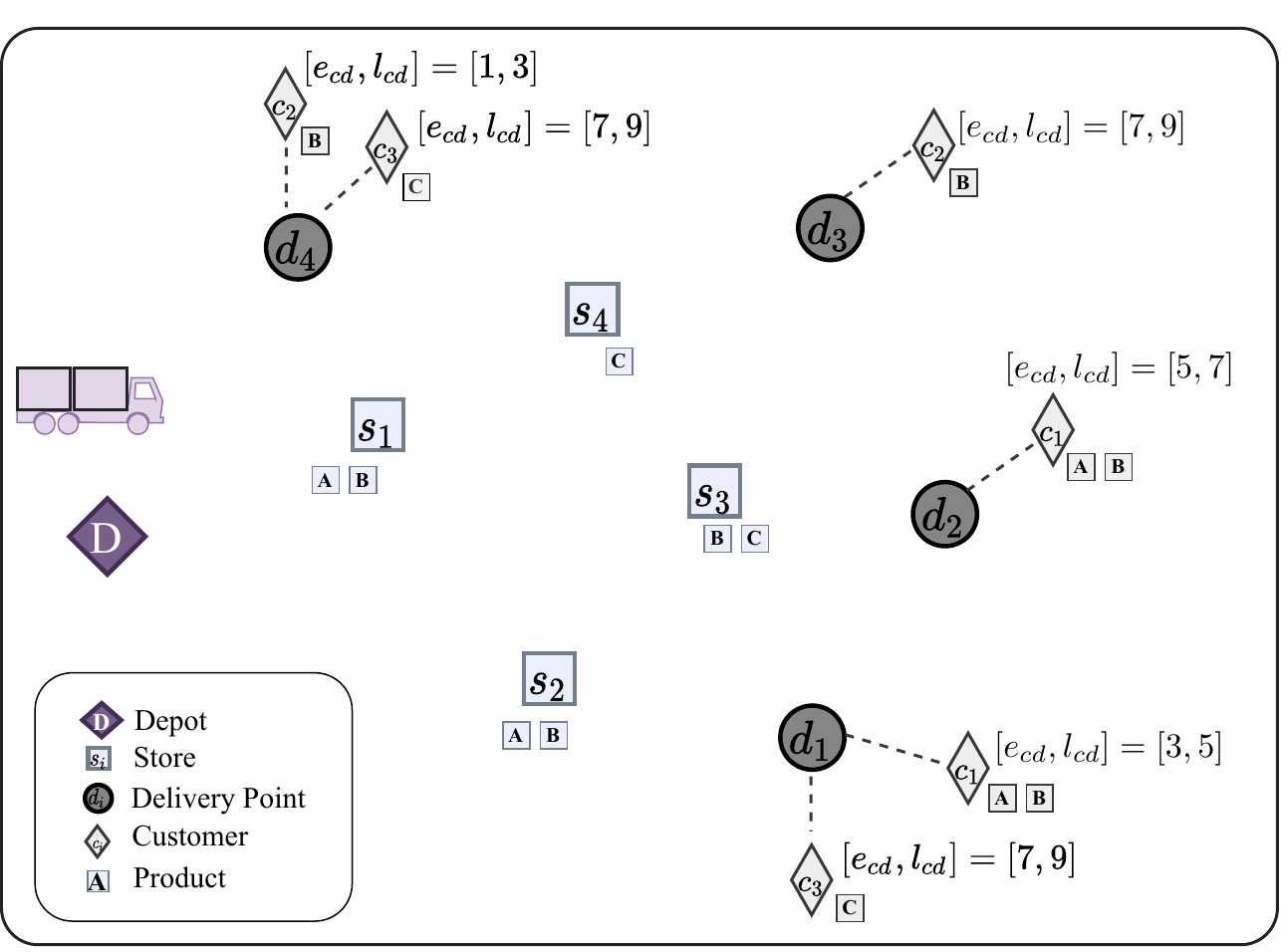}
        \subcaption{Setting}\label{fig:ex_2_a}
    \end{minipage}\hspace{0.01\textwidth}
    \begin{minipage}{0.4\textwidth}
        \centering
        \includegraphics[width=\linewidth]{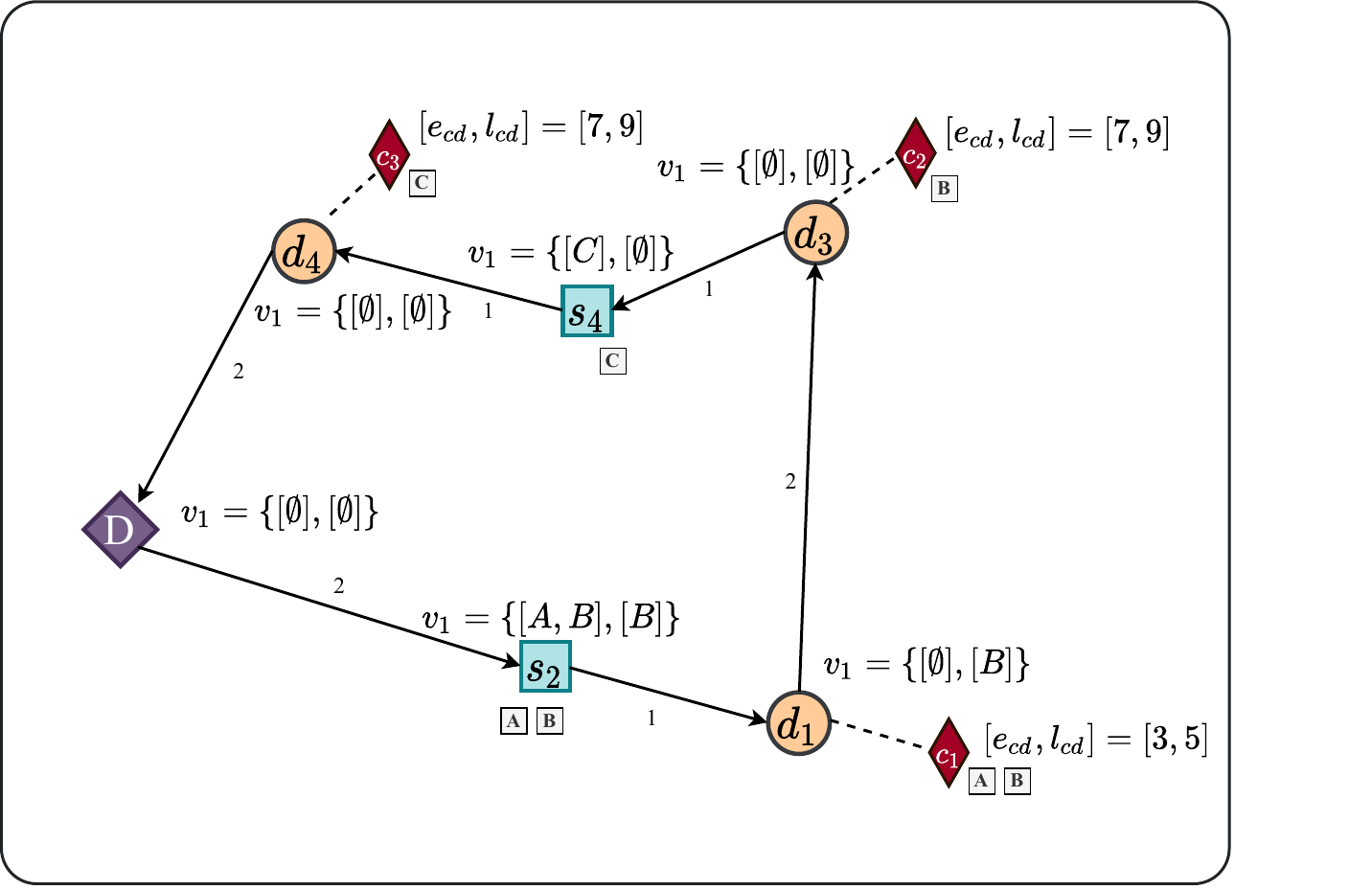}
        \subcaption{Routing solution}\label{fig:ex_2_b}
    \end{minipage}
    \caption{Extension of Example 1 adding the compartments and time-windows dimensions to the problem. \rev{In this illustrative route, waiting at delivery points is allowed when a vehicle arrives before the opening of the corresponding customer time window.}}
    \label{fig:pickup_intro_2}
\end{figure}

To the best of our knowledge, this study is the first to explore a pickup and delivery problem that combines multiple stores, flexible delivery points, and customer-specific compartment constraints. While multi-compartment vehicles have been previously studied in VRP contexts \citep{Coelho2015}, and multi-pickup locations have been considered in various studies \citep{nagyHeuristicAlgorithmsSingle2005}, our work introduces a unique combination of features that presents novel challenges. \blue{Figure \ref{fig:pickup_intro_2} extends the example of Figure \ref{fig:pickup_intro} by adding a time window to each alternative delivery point and by tracking the occupancy of the vehicle’s two compartments along the route. Combining alternative delivery points, delivery-point-specific time windows and compartment reuse makes the \prob significantly harder to solve than its building blocks, and calls for dedicated solution methods.}

\blue{In addressing the challenging \prob and developing multiple solution approaches to tackle its inherent complexity, this paper delivers the following key contributions:
\begin{enumerate}

\item \textbf{Problem Setup and Formulation}: We introduce and formally define the \prob, providing a mathematical model that captures all relevant constraints and objectives.

\item \textbf{Exact Method Development}: To improve the performance of exact methods, we propose \mikele{valid inequalities, dominance-based route restrictions, and symmetry-breaking techniques} \textcolor{black}{that improve solver performance on small and medium instances}.

\item \textbf{Heuristic Approaches}: Recognizing the limitations of exact methods for larger instances, we develop four heuristic methods: a sequential Adaptive Large Neighborhood Search (sALNS), a parallelized extension (pALNS), a Deep Reinforcement Learning Hyperheuristic (DRLH), and a hybrid Deep Reinforced Parallel ALNS (DRL-pALNS) that combines parallelization with DRL.

\item \textbf{Computational Validation}: We perform extensive computational experiments to assess the effectiveness of the proposed methods, benchmark their performance, and validate the quality of the solutions obtained.

\end{enumerate}
}

From a practical perspective, our work provides valuable insights for logistics providers and retailers implementing flexible delivery services in urban areas and \blue{efficient methods able to handle large-scale instances arising in real-world applications.}


The remainder of this article is organized as follows. Section \ref{sec:lit_rev} provides a review of related literature, focusing on pickup and delivery problems, multi-compartment vehicle routing, and flexible delivery location problems.
\blue{Section \ref{sec:probdef} presents a formal definition of the \prob and introduces the mathematical formulation with additional \mikele{valid inequalities and optimality-preserving reductions}. Section \ref{sec:bnc} presents the description of our Branch-and-Cut algorithm. Section \ref{sec:alns} introduces the first efficient heuristic (sALNS) we develop to solve the \prob and provides an efficient parallelized framework for the ALNS (pALNS). Exploring additional strategies making use of DRL, we introduce our DRLH algorithm in Section \ref{sec:drlh}, and additionally provide a modular framework (DRL-pALNS) integrating DRL together with pALNS. We present extensive experimental results in Section \ref{sec:experimental-results}, and conclude with our final remarks in Section \ref{sec:conclusion}.}


\section{Literature Review}\label{sec:lit_rev}


The \prob we introduce in this article fits in the area of PDPs, an extensively studied VRP-type with additional constraints regarding the precedence of pickup before delivery. Specifically, \prob considers vehicles with compartments, similar to studies such as \cite{Hubner2019}, \cite{Ostermeier2018b}, and \cite{Schwerdfeger2020OptimizingTC} and handles product pickup choices and customers' delivery point and time-window decisions. In this section, we provide a literature review that first briefly introduces the generic VRP and PDP problems and then examines related PDP problems with multiple compartments and alternative delivery locations.



\blue{\cite{cordeau2007vehicle} provide a well-framed overview of various VRPs, focusing on the main exact and heuristic methods available at the time to solve variants of the problem. One of the earliest and most influential extensions, the Capacitated VRP, is described in \cite{Laporte1983}. A more recent overview by \cite{Mor2022} shows how the field has evolved, highlighting the emergence of new, practically relevant variants such as the VRP with split deliveries \citep{Archetti2012}, the Inventory Routing Problem (IRP) \citep{Archetti2016}, and the Multi-product Inventory Routing Problem \citep{Lagana2015}.

VRP variants often emerge from specific operational requirements, including time constraints, time windows, or structured pickup and delivery sequences \citep{Lahyani2015, Alcaraz2019, liBranchpricecut2019}. The implementation of such constraints leads to what are known as \textit{rich VRPs}, a diverse and growing group of problems characterized by multiple, often overlapping, real-world constraints \citep{Lahyani2015, aziezExactAlgorithmsMultipickup2020}.}


The \prob closely resembles the characteristics of a rich VRP, and more precisely, it is an extension of the standard PDP \citep{Battarra2014, Berbeglia2007, Mor2022}. The PDP shows extensive applications in logistics and transportation systems. Indeed, in response to growing complexities, over the years, PDP variants (e.g., \cite{dumas1991pickup, Baldacci2011} which consider time-windows)  have evolved to incorporate additional real-world constraints, leading to specialized versions that address many real-life logistics requirements (e.g., cold chain logistics by \cite{Deng2023}).

\cite{aziezExactAlgorithmsMultipickup2020} and \cite{naccacheMultipickupDeliveryProblem2018} study variants of the PDP where vehicles have multiple pickup points to visit before being able to deliver. They solve the Multi-Pickup and Delivery Problem with Time Windows (MPDPTW), which, unlike our problem, ensures that all pickup points are pre-selected and known in advance.
While, in many scenarios, it is indeed known which pickup points a route needs to visit before performing a certain delivery \citep{aziezExactAlgorithmsMultipickup2020, hernandez-perezMulticommodityPickupanddeliveryTraveling2014, Cote2012}, in situations such as grocery delivery in urban areas, even though ordered from the same platform, products might be available in different stores. Or, more widely, the growing omnichannel platforms allow users to order products from different store chains. Therefore, a pickup choice has to be made on where actually to pick up the required products and also the separation between which customers can be served by which route/vehicle based on the area of delivery, time-windows, product-types, etc. \citep{gao2022effect}.


As logistics requirements grow in complexity, accommodating additional requirements, the demand for transporting different types of products safely and efficiently increases. In this framework, the Multi-Compartment Vehicle Routing Problem (MCVRP or VRPMC) has received considerable attention (see \cite{Coelho2015} for a classification of models and exact algorithms). \cite{ostermeier2018a}, for instance, study vehicle selection for the MCVRP in food delivery scenarios, where a single vehicle often requires separate refrigerated, frozen, and dry-goods compartments to maintain freshness and safety. This arrangement is crucial in food logistics and industries like pharmaceuticals, where products have specific storage needs. The MCVRP model enables vehicles to carry different types of products in one trip, preventing spoilage by keeping products in separate compartments, as studied by \cite{Hubner2019, Ostermeier2018b}. Their studies illustrate how logistics companies could use multi-compartment vehicles in different settings considering both fixed and flexible compartments. Extending on using vehicles with compartments in the PDP setting, \cite{aerts2024b} introduce the pickup and delivery problem with time windows and multiple compartments (PDPTWMC). They propose a Branch-Price-and-Cut algorithm to solve the PDPTWMC and provide extensive computational tests considering compartment flexibility. Their algorithm can solve instances with up to 75 customers within one hour of computational time.

MCVRP and PDPTWMC applications are prominent in food delivery, waste collection, and pharmaceutical logistics, where multi-compartment routing solutions have demonstrated significant improvements in operational efficiency \citep{hassanzadeh2014multi}. Various configurations of compartment capacity have also been explored, with some studies focusing on fixed compartment sizes, while others examine flexible compartment capacities to adapt to dynamic demand \citep{van2013multi}.

\blue{Recent studies on compartmentalized vehicles highlight emerging applications in logistics, particularly through Mobile Parcel Lockers (MPLs) where individual compartments are dedicated to single customers. This approach allows for secure, customer-specific deliveries and enables new last-mile delivery opportunities, especially in dense urban areas \citep{kotschau_2025, Schwerdfeger2020OptimizingTC, Schwerdfeger2022WhoMT, Wang_Bi_Chen_2020}.}

\cite{Schwerdfeger2020OptimizingTC} focused on mobile parcel lockers, introducing the Mobile Locker Location Problem (MLLP) and providing a MILP formulation of the problem together with a fast greedy heuristic. The research compared the fleet size needed for mobile lockers to that of stationary ones (specifically, traditional parcel lockers). The objective was to minimize the total locker fleet while meeting all customer demands. Results from the final tests indicate that using stationary lockers requires a significantly larger fleet, up to 400\% more than mobile lockers. An additional extension from this work \citep{Schwerdfeger2022WhoMT} further examined different mobile locker variants, including autonomous and human-driven mobile lockers mounted on or loaded onto vehicles. They introduced a flexible heuristic multi-stage optimization approach to minimize total costs while servicing customers with a predefined service level. The study compared six locker concepts on instances with varying numbers of parking positions and found that mobile lockers, especially loaded locker modules, can improve customer service by providing shorter walking distances. This suggests that mobile parcel lockers could be a promising solution for improving last-mile delivery efficiency, providing customer flexibility and independence in autonomously picking the products in selected locations.


To satisfy this growing need for flexibility and reduce the number of missed deliveries, tighter time windows play an important role. In addition, accommodating customer preferences calls for alternative delivery locations, each with its own time window. This aspect is rarely addressed in the VRP literature, and even less so for PDPs. An example of alternative locations is given by \cite{dragomir2022}, who highlight the increasing demand for out-of-home delivery options \citep{janinnoff2024}.

Provided with this context, we can now introduce in detail \prob, which accommodates various delivery locations for each client with their corresponding time frames, together with different pickup options based on product availability at nearby stores. \blue{As various solution methodologies for the \prob will be introduced in the following sections, additional references will be provided at that stage, where they will be more directly relevant and informative.} \rev{To better position our contribution with respect to the existing literature, we emphasize that the novelty of \prob does not lie in any one of these ingredients in isolation, but in their joint integration: customer-specific product availability across multiple stores, alternative delivery points, delivery-point-specific time windows, and compartment-based customer separation within the same routing framework. This combination defines a materially different decision structure from the related PDP and multi-compartment routing variants discussed above.}


\section{Mathematical Formulation}\label{sec:probdef}

The \prob addresses a distribution network where a fleet of vehicles, \( V \), is responsible for fulfilling customer demands by collecting products from a set of stores, \( S \), and delivering them to specified delivery points, \( D \), within designated time windows. We can represent this system on a directed graph \( G = (N, A) \), where \( N = \{0\} \cup S \cup D \) represents all nodes: the depot (node 0), stores \( S = \{1, ..., n\} \), and delivery points \( D = \{n+1, ..., m\} \). The arcs \( A = \{(i,j) : i, j \in N,\, i \neq j\} \) connect these nodes, indicating possible routes for the vehicles. \rev{The graph contains no self-loops, and all summations over node pairs in the formulation implicitly range over the arcs in $A$ (i.e., over pairs with $i \neq j$).}

Each customer \( c \in C \) has a distinct request defined by a subset of products \( P_c \subseteq P \) and a set of possible delivery locations \( D_c \subseteq D \). \blue{For each delivery location \( d \in D_c \), the service must \blue{respect a} specified time window \([e_{cd}, l_{cd}]\).} \rev{We assume that every requested product is available at at least one eligible store and that each requested product is collected exactly once from a single eligible store in $S_p$ (no split pickups).}

\mikele{All vehicles $v \in V$ are equipped with $Q$ compartments. We assume that each customer's complete order fits within one compartment; therefore, vehicle capacity is modeled as the maximum number $Q$ of customer orders that can be carried simultaneously.} Vehicles are dispatched from and must return to the depot, serving each customer at only one delivery point \( d \in D_c \) \blue{(when more than one is available for a certain customer)}. \rev{Travel times are strictly positive and satisfy the triangle inequality, as is the case for the Euclidean instances used in our experiments. \textcolor{black}{Since the formulation uses a single arrival time and a single departure time per node and vehicle, each vehicle visits each node at most once; this is a modeling assumption of the \prob.} Finally, if two customers assigned to the same vehicle select the same delivery point, they are served during the same stop, which implicitly requires their time windows to overlap.}

\blue{The mathematical model for the \prob} incorporates several parameters to capture the operational aspects of the distribution network. To track customer requirements, we use the binary parameter $o_{cp}$, which indicates whether customer \( c \) has requested product \( p \). \rev{We denote by $S_p \subseteq S$ the set of stores where product $p$ is available.} Time considerations are managed through two key parameters: the time window parameters $e_{cd}$ and $l_{cd}$, which specify when customer \( c \) can receive service at delivery point \( d \), and the travel time parameter $t_{ij}$, representing the duration of travel between two nodes \( i \) and \( j \). \blue{Additionally,} the economic aspect is captured by the travel cost parameter $c_{ij}$, which is proportional to the travel time \blue{multiplied } with a cost constant \( \lambda \), \mikele{and by a fixed vehicle-use cost $\kappa_v$ if vehicle $v$ departs the depot. Since the fleet is homogeneous, $\kappa_v=\kappa$ for all $v \in V$; we retain the index $v$ only for notational generality. The notation $f(\cdot)$ is reserved for the objective-function value, while $f_{iv}$ denotes the departure time of vehicle $v$ from node $i$. Fleet homogeneity also justifies the symmetry-breaking restriction of Section~\ref{sec:vi}.} \rev{We also use a Big-$M$ constant $M$ (set as an upper bound on route duration) to linearize time and logic constraints.}

To model the decisions in this system, we employ both binary and continuous variables. The routing decisions are primarily captured through binary variables, with $x_{ijv}$ tracking whether vehicle \( v \) uses the arc between nodes \( i \) and \( j \). The pickup operations are modeled using binary variables $y_{scpv}$, which indicates if vehicle \( v \) collects product \( p \) for customer \( c \) from store \( s \). Customer assignments are managed through binary variables $z_{cv}$, specifying which vehicle $v$ serves each customer $c$, while delivery locations are determined by $w_{vdc}$, indicating the chosen delivery point $d$ for each pair of customer $c$ and vehicle $v$. \rev{Vehicle utilization is captured by the departure indicator $\sum_{j \in N: j \neq 0} x_{0jv}$.}

The timing of operations is handled through continuous variables: $a_{iv}$ and $f_{iv}$ represent the arrival and departure times of vehicle \( v \) at each node \( i \), respectively. \rev{We assume zero service times at nodes and allow waiting, so departures can be later than arrivals. In particular, at a delivery point the service-start time coincides with $f_{dv}$, which is therefore the quantity constrained by the selected time window.} The loading state of vehicles is tracked using $q_{vci}$, which \rev{indicates whether the compartment for customer \( c \) in vehicle \( v \) is occupied immediately after leaving node \( i \)}, ensuring proper capacity management throughout the route. To avoid non-convex constraints while tracking the load of each compartment, we additionally introduce $\phi_{vcij}$ to linearize the product $x_{ijv}q_{vci}$. \mikele{The variable $\phi_{vcij}$ is declared continuous in $[0,1]$. The linearization constraints \eqref{eq:phi_lin_1}--\eqref{eq:phi_definition} force it to take a binary value whenever $x_{ijv}$ and $q_{vci}$ are binary, so declaring it continuous does not change the integer-feasible solutions and reduces the number of integer variables.}
\blue{A summary of the introduced sets, parameters, and variables is provided in Table \ref{tab:param_summary}} and the \prob can be formulated below.
\begin{table}[h!]
\centering
\caption{Sets, Parameters, and Variables.}
\label{tab:param_summary}
\footnotesize
{\color{black}
\begin{tabular}{ll}
\hline
\multicolumn{2}{l}{\textbf{Sets}} \\
\hline
$V$ & Set of vehicles \\
$S$ & Set of stores where products are collected \\
$D$ & Set of delivery points \\
$C$ & Set of customers \\
$P$ & Set of products \\
$N$ & Set of all nodes $\{0\} \cup S \cup D$, where $0$ represents the depot \\
$P_c$ & Subset of products requested by customer $c$ \\
$\rev{S_p}$ & \rev{Set of stores where product $p$ is available} \\
$D_c$ & Subset of possible delivery points for customer $c$ \\
\hline
\multicolumn{2}{l}{\textbf{Parameters}} \\
\hline
$o_{cp}$ & Binary parameter indicating if customer $c$ requests product $p$ \\
$e_{cd}$ & Earliest time for service to begin at delivery point $d$ for customer $c$ \\
$l_{cd}$ & Latest time for service to begin at delivery point $d$ for customer $c$ \\
$t_{ij}$ & Travel time between nodes $i$ and $j$ \\
$c_{ij}$ & Travel cost between nodes $i$ and $j$ (proportional to travel time) \\
\mikele{$\kappa_v$} & \mikele{Fixed cost assigned if vehicle $v$ departs the depot} \\
\mikele{$Q$} & \mikele{Number of compartments in each vehicle (maximum simultaneously carried customer orders)} \\
$\lambda$ & Cost constant for travel time \\
$\rev{M}$ & \rev{Big-$M$ constant used in time/logic constraints (upper bound on route duration)} \\
\hline
\multicolumn{2}{l}{\textbf{Variables}} \\
\hline
$x_{ijv}$ & Binary: 1 if vehicle $v$ travels from node $i$ to node $j$, 0 otherwise \\
$y_{scpv}$ & Binary: 1 if vehicle $v$ collects product $p$ for customer $c$ from store $s$, 0 otherwise \\
$z_{cv}$ & Binary: 1 if customer $c$ is served by vehicle $v$, 0 otherwise \\
$w_{vdc}$ & Binary: 1 if vehicle $v$ delivers to point $d$ for customer $c$, 0 otherwise \\
$a_{iv}$ & Continuous: arrival time of vehicle $v$ at node $i$ \\
$f_{iv}$ & Continuous: departure time of vehicle $v$ from node $i$ \\
$\rev{q_{vci}}$ & \rev{Binary: 1 if the compartment for customer $c$ in vehicle $v$ is occupied immediately after leaving node $i$} \\
\mikele{$\phi_{vcij}$} & \mikele{Continuous in $[0,1]$: linearization of $x_{ijv}q_{vci}$; binary-valued when $x_{ijv}$ and $q_{vci}$ are binary} \\
\hline
\end{tabular}
}
\end{table}

\ \\
\begin{align}
\blue{\min} \quad & \rev{\sum_{v \in V} \sum_{i \in N} \sum_{j \in N} c_{ij} x_{ijv} + \sum_{v \in V} \mikele{\kappa_v} \sum_{j \in N: j \neq 0} x_{0jv}} \tag{Obj} \label{eq:objective}\\
 \textit{s.t.} \quad & \rev{\sum_{j \in N: j \neq 0} x_{0jv} \leq 1}, & \rev{\forall v \in V} \label{eq:depot_start} \\
& \rev{\sum_{i \in N: i \neq 0} x_{i0v} = \sum_{j \in N: j \neq 0} x_{0jv}}, & \rev{\forall v \in V} \label{eq:depot_end} \\
& \sum_{j \in N} x_{ijv} - \sum_{j \in N} x_{jiv} = 0, & \forall i \in N, v \in V \label{eq:flow_conservation} \\
& \sum_{v \in V} z_{cv} = 1, & \forall c \in C \label{eq:cust_assignment} \\
& \rev{\sum_{s \in S_p} y_{scpv} = o_{cp} z_{cv}}, & \rev{\forall c \in C, p \in P, v \in V} \label{eq:pickup_link} \\
& y_{scpv} \leq z_{cv}, & \forall s \in S, p \in P, c \in C, v \in V \label{eq:pickup_valid} \\
& \sum_{d \in D_c} w_{vdc} = z_{cv}, & \forall v \in V, c \in C \label{eq:delivery_choice} \\
& \rev{\sum_{i \in N} x_{idv} \geq w_{vdc}}, & \rev{\forall v \in V, c \in C, d \in D_c} \label{eq:visit_delivery} \\
& \rev{\sum_{j \in N} x_{sjv} \geq y_{scpv}}, & \rev{\forall v \in V, s \in S, c \in C, p \in P} \label{eq:visit_pickup} \\
& \rev{f_{iv} \geq a_{iv}}, & \rev{\forall i \in N \setminus \{0\}, v \in V} \label{eq:departure_after_arrival} \\
& a_{jv} \geq f_{iv} + t_{ij} - M(1 - x_{ijv}), & \forall i,j \in N, v \in V \label{eq:time_continuity} \\
& \rev{a_{dv} \geq f_{sv} + t_{sd} - M\,(2 - y_{scpv} - w_{vdc})}, & \rev{\forall c \in C, p \in P, s \in S_p, d \in D_c, v \in V} \label{eq:pickup_before_delivery_time} \\
& \rev{f_{dv} \geq e_{cd} - M\,(1 - w_{vdc})}, & \rev{\forall c \in C, d \in D_c, v \in V} \label{eq:tw_lower_bound} \\
& \rev{f_{dv} \leq l_{cd} + M\,(1 - w_{vdc})}, & \rev{\forall c \in C, d \in D_c, v \in V} \label{eq:tw_upper_bound} \\
& q_{vc0} = 0, & \forall v \in V, \rev{c \in C} \label{eq:compartment_initial}\\
& q_{vcs} \geq y_{scpv}, & \forall v \in V, c \in C, s \in S, p \in P \label{eq:compartment_pickup} \\
& \rev{\sum_{c \in C} q_{vci} \leq Q}, & \rev{\forall v \in V, i \in N} \label{eq:compartment_capacity} \\
& \rev{q_{vcd} \leq 1 - w_{vdc}}, & \rev{\forall v \in V, c \in C, d \in D_c} \label{eq:compartment_delivery_1} \\
& \rev{\sum_{i \in N} \phi_{vcid} \geq w_{vdc}}, & \rev{\forall v \in V, c \in C, d \in D_c} \label{eq:compartment_delivery_2} \\
& \rev{q_{vcj} \geq \sum_{i \in N} \phi_{vcij}}, & \rev{\forall v \in V, c \in C, j \in N \setminus D} \label{eq:compartment_flow_1} \\
& \rev{q_{vcd} \geq \sum_{i \in N} \phi_{vcid} - w_{vdc}}, & \rev{\forall v \in V, c \in C, d \in D_c} \label{eq:compartment_flow_2} \\
& \rev{q_{vcd} \geq \sum_{i \in N} \phi_{vcid}}, & \rev{\forall v \in V, c \in C, d \in D \setminus D_c} \label{eq:compartment_flow_noneligible} \\
& \rev{q_{vcs} \leq \sum_{i \in N} \phi_{vcis} + \sum_{p \in P} y_{scpv}}, & \rev{\forall v \in V, c \in C, s \in S} \label{eq:compartment_flow_3} \\
& \rev{\phi_{vcij} \leq x_{ijv}}, & \rev{\forall v \in V, c \in C, i,j \in N} \label{eq:phi_lin_1} \\
& \rev{\phi_{vcij} \leq q_{vci}}, & \rev{\forall v \in V, c \in C, i,j \in N} \label{eq:phi_lin_2} \\
& \rev{\phi_{vcij} \geq x_{ijv} + q_{vci} - 1}, & \rev{\forall v \in V, c \in C, i,j \in N} \label{eq:phi_definition}
\end{align}

\mikele{All arc-indexed quantities are defined over ordered pairs $i,j \in N$ with $i \neq j$; self-loop arcs are excluded from the model. The variable domains are $x_{ijv}, y_{scpv}, z_{cv}, w_{vdc}, q_{vci} \in \{0,1\}$, $\phi_{vcij} \in [0,1]$, and $a_{iv}, f_{iv} \geq 0$ for all admissible index combinations.}

The MILP formulation is defined by the objective function \eqref{eq:objective} and constraints \eqref{eq:depot_start}-\eqref{eq:phi_definition}. \blue{The objective function \eqref{eq:objective} minimizes the total routing cost, which includes the travel cost over all arcs used by the vehicles and a fixed cost applied for each vehicle \rev{that departs the depot}.} \rev{In our computations we use a conservative data-derived Big-$M$ bound based on the latest delivery window and an upper bound on route duration, which safely deactivates the corresponding time/logical constraints when $w_{vdc}=0$ or $x_{ijv}=0$. These constants can be tightened further on an arc-by-arc basis (e.g., setting $M_{ij} = \bar{T} + t_{ij}$ in \eqref{eq:time_continuity}, with $\bar{T}$ the route-duration bound) without affecting validity; in the reported experiments a single conservative bound was used.} The formulation integrates a detailed set of constraints to address the complex requirements of vehicle routing, customer assignments, and capacity limits in a multi-compartment pickup and delivery setup. The depot routing constraints \eqref{eq:depot_start} and \eqref{eq:depot_end} set a fixed starting and ending point for each vehicle, beginning and ending at the depot.
Path flow conservations \eqref{eq:flow_conservation} then ensure that if a vehicle arrives at a location, it must also depart from it, creating a consistent, uninterrupted route. To maintain exclusivity in customer service, the model includes customer-vehicle assignment constraints \eqref{eq:cust_assignment} that assign each customer to a single vehicle, with product pickup constraints \eqref{eq:pickup_link} and \eqref{eq:pickup_valid} further specifying that each requested product is picked up exactly once by the assigned vehicle from an eligible store. \rev{Delivery point selection is handled through constraints \eqref{eq:delivery_choice}, which ensure that each customer is served at exactly one chosen delivery point by its assigned vehicle.} Constraints \eqref{eq:visit_delivery} and \eqref{eq:visit_pickup} are included to establish continuity between routing and the tasks associated with each customer. If a vehicle serves a customer at one of its chosen delivery points, the path it follows must include an arrival at that point. Likewise, if a vehicle collects a product from a store, it must stop at and depart from that store, aligning routes with customer needs. The overall timing of the routes is ensured by constraints  \eqref{eq:departure_after_arrival}, which require vehicles to depart from \rev{non-depot} nodes only after their arrival, and \eqref{eq:time_continuity}, which link arrival and departure times across arcs. \rev{At the depot, $f_{0v}$ denotes the initial departure time of vehicle $v$ and $a_{0v}$ its final return time; these two variables are deliberately left decoupled, which keeps constraints \eqref{eq:time_continuity} consistent on the first and last arcs of a route. Since travel times are strictly positive, constraints \eqref{eq:departure_after_arrival}--\eqref{eq:time_continuity} also act as subtour-elimination constraints and \textcolor{black}{enforce the single-visit assumption}: the depot appears only as the start and end of a route by \eqref{eq:depot_start}--\eqref{eq:depot_end}, and time strictly increases along any sequence of used arcs between non-depot nodes, so no cycle avoiding the depot and no repeated visit can occur in an integer feasible solution.} Constraints \eqref{eq:pickup_before_delivery_time} ensure that products for each customer are picked up before they are delivered. \rev{Time window constraints \eqref{eq:tw_lower_bound} and \eqref{eq:tw_upper_bound} enforce that the service-start / departure time at the selected delivery point lies within $[e_{cd}, l_{cd}]$ whenever $w_{vdc}=1$.} Compartment capacity is initially set to empty (constraints \eqref{eq:compartment_initial}), then updated as products are picked up (constraints \eqref{eq:compartment_pickup}), marking the compartments as occupied by the respective customer. At each node along the route, constraints \eqref{eq:compartment_capacity} make sure that the number of occupied compartments is limited to $Q$ over the whole route. \rev{Constraints \eqref{eq:compartment_delivery_1}--\eqref{eq:compartment_flow_3} propagate compartment occupancy along the route, allow activation at stores through pickups, and release it only at the customer's selected delivery point, while \eqref{eq:phi_lin_1}--\eqref{eq:phi_definition} provide the linearization linking $x_{ijv}$ and the post-node occupancy state $q_{vci}$. In particular, the propagation constraints \eqref{eq:compartment_flow_1}, \eqref{eq:compartment_flow_2}, and \eqref{eq:compartment_flow_noneligible} jointly cover every type of intermediate node (non-delivery nodes, eligible delivery points, and delivery points at which customer $c$ is not served), so that an occupied compartment remains occupied at every node between pickup and delivery and the capacity constraints \eqref{eq:compartment_capacity} correctly account for all on-board orders along the entire route. Since the depot belongs to $N \setminus D$, constraints~\eqref{eq:compartment_flow_1} together with~\eqref{eq:compartment_initial} also ensure that all compartments are empty upon return to the depot.}

\subsection{\mikele{Model Strengthening and Optimality-Preserving Reductions}} \label{sec:vi}

\mikele{To strengthen the formulation, we distinguish between conventional valid inequalities and optimality-preserving reductions. A valid inequality is satisfied by every integer-feasible solution of the base formulation. By contrast, a dominance-based restriction may remove feasible routes but preserves at least one optimal solution. We also identify projection-preserving occupancy normalization, symmetry breaking, and data-derived preprocessing fixings separately. Only constraints \eqref{eq:arc_capacity} and \eqref{eq:vehicle_departure_link} are referred to below as conventional valid inequalities; constraints \eqref{eq:route_start_store}--\eqref{eq:store_visit_logic} are dominance-based route restrictions. Constraint \eqref{eq:occupancy_assignment} normalizes auxiliary occupancy variables without changing the projected routing solution or objective value, constraint \eqref{eq:vehicle_symmetry} removes equivalent vehicle-label permutations, and constraints \eqref{eq:product_store_compat} and \eqref{eq:invalid_delivery_points} are preprocessing fixings.}

\vspace{-0.05cm}
\noindent \textbf{\underline{\mikele{Consistency strengthening and preprocessing}}}

\mikele{The following constraints link compartment occupancy, customer assignment, product availability, and routing, but have different mathematical roles. Constraint \eqref{eq:occupancy_assignment} is a projection-preserving normalization of the auxiliary occupancy variables, constraint \eqref{eq:product_store_compat} is a preprocessing fixing, and constraint \eqref{eq:arc_capacity} is a conventional valid inequality that strengthens the linear relaxation.}
\begin{align}
& \rev{q_{vci} \leq z_{cv}}, & \rev{\quad \forall v \in V, c \in C, i \in N} \tag{27} \label{eq:occupancy_assignment}\\
& \rev{y_{scpv} = 0}, & \rev{\quad \forall s \in S \setminus S_p, p \in P, c \in C,  v \in V} \tag{28} \label{eq:product_store_compat}\\
& \rev{\sum_{c \in C} \phi_{vcij} \leq Q \, x_{ijv}}, & \rev{\quad \forall v \in V, \, i,j \in N}  \tag{29} \label{eq:arc_capacity}
\end{align}

\mikele{Constraint \eqref{eq:occupancy_assignment} states that the compartment dedicated to customer $c$ on vehicle $v$ can be occupied only if $c$ is assigned to $v$. The base formulation permits spurious activations of the auxiliary occupancy variables, but these activations only consume capacity: every feasible solution admits an equivalent solution of identical routing decisions and cost in which occupancy takes its minimal consistent values. Thus, \eqref{eq:occupancy_assignment} preserves the projected feasible routing solutions and at least one optimal extended solution, but it is not classified here as a conventional valid inequality for every auxiliary-variable representation of the base formulation. Constraint \eqref{eq:product_store_compat} fixes $y_{scpv}=0$ whenever store $s$ does not stock product $p$ and is applied as preprocessing. Constraint \eqref{eq:arc_capacity} states that at most $Q$ occupied compartments can traverse an arc, and only when that arc is used. It is satisfied by every integer-feasible solution: when $x_{ijv}=1$ it follows from the node-capacity constraints \eqref{eq:compartment_capacity}, and when $x_{ijv}=0$ all $\phi_{vcij}$ vanish by \eqref{eq:phi_lin_1}. It nevertheless cuts fractional points not excluded by \eqref{eq:compartment_capacity} and the term-by-term linearization \eqref{eq:phi_lin_1}--\eqref{eq:phi_definition}.}\\

\vspace{-0.3cm}
\noindent \textbf{\underline{\mikele{Dominance-based route initiation and termination restrictions}}}

\mikele{The base formulation permits pass-through visits, namely stops at which neither a pickup nor a delivery is performed. After such visits are removed, the first node visited by a used vehicle must be a store and the last must be a delivery point, because no delivery can occur before the required products are collected. This motivates the following dominance-based restrictions:}
\begin{align}
& \rev{\sum_{i \in S} x_{0iv} = \sum_{j \in N: j \neq 0} x_{0jv}}, & \rev{\quad \forall v \in V} \tag{30} \label{eq:route_start_store}\\
& \rev{\sum_{i \in D} x_{i0v} = \sum_{j \in N: j \neq 0} x_{0jv}}, & \rev{\quad \forall v \in V} \tag{31} \label{eq:route_end_delivery}
\end{align}
\mikele{Constraints \eqref{eq:route_start_store} and \eqref{eq:route_end_delivery} ensure that each used vehicle begins its route at a store and ends it at a delivery point. Equivalently, they fix $x_{0dv}=0$ for all $d \in D$ and $x_{s0v}=0$ for all $s \in S$, which is how they are implemented.}\\

\vspace{-0.3cm}
\noindent \textbf{\underline{\mikele{Dominance-based visit restrictions and valid departure linking}}}

\mikele{Constraints \eqref{eq:delivery_point_visit_logic_alt} and \eqref{eq:store_visit_logic} exclude pass-through visits at delivery points and stores, respectively, and are therefore dominance-based restrictions. Constraint \eqref{eq:vehicle_departure_link} is instead a conventional valid inequality: every integer-feasible solution that assigns a customer to a vehicle must use that vehicle.}
\begin{align}
& \sum_{i \in N} x_{idv} \leq \sum_{c \in C} w_{vdc}, & \quad \forall d \in D, v \in V \tag{32} \label{eq:delivery_point_visit_logic_alt}\\
& \rev{\sum_{j \in N} x_{sjv} \leq \sum_{c \in C} \sum_{p \in P} y_{scpv}}, & \quad \rev{\forall s \in S, v \in V} \tag{33} \label{eq:store_visit_logic}\\
& \rev{\sum_{j \in N: j \neq 0} x_{0jv} \geq z_{cv}}, & \quad \rev{\forall c \in C, v \in V} \tag{34} \label{eq:vehicle_departure_link}
\end{align}

\mikele{Constraint \eqref{eq:delivery_point_visit_logic_alt} allows a delivery-point visit only when at least one customer is served there, while \eqref{eq:store_visit_logic} allows a store visit only when at least one product is collected there. No big-$M$ constant is required because each node is visited at most once per vehicle. Constraint \eqref{eq:vehicle_departure_link} states that a vehicle serving a customer must depart from the depot. This property holds for every integer-feasible solution by flow conservation and the time constraints, but it need not hold in the linear relaxation, where the big-$M$ time constraints \eqref{eq:time_continuity} only weakly exclude fractional subtours disconnected from the depot. Hence, \eqref{eq:vehicle_departure_link} is a valid inequality that strengthens both the relaxation and the vehicle fixed-cost contribution to the objective bound.}

\mikele{The dominance-based restrictions \eqref{eq:route_start_store}--\eqref{eq:store_visit_logic} may remove routes that are feasible in the base formulation. Nevertheless, under the triangle inequality satisfied by our travel times, bypassing a pass-through node cannot increase travel cost or travel time. Because waiting is allowed, any earlier arrival caused by the bypass can be absorbed without violating a delivery time window, while customer assignments, pickups, deliveries, and on-board loads remain unchanged. Repeatedly removing pass-through visits therefore transforms any feasible route into one satisfying these restrictions at no greater cost. Consequently, the restrictions preserve at least one optimal solution, but they are not valid inequalities in the conventional sense.}\\

\vspace{-0.3cm}
\noindent \textbf{\underline{\mikele{Symmetry breaking and preprocessing}}}

\mikele{The final two constraints have separate roles: \eqref{eq:vehicle_symmetry} removes equivalent vehicle-label permutations, whereas \eqref{eq:invalid_delivery_points} is a data-derived preprocessing fixing.}
\begin{align}
& \rev{\sum_{c \in C} z_{cv} \leq \sum_{c \in C} z_{c,v-1}}, & \rev{\quad \forall v \in V \setminus \{1\}} \tag{35} \label{eq:vehicle_symmetry}\\
& \rev{w_{vdc} = 0}, & \rev{\quad \forall c \in C, d \in D \setminus D_c, v \in V} \tag{36} \label{eq:invalid_delivery_points}
\end{align}

\mikele{Constraint \eqref{eq:vehicle_symmetry} orders vehicle utilization. It may remove a feasible solution expressed with one vehicle labeling, but fleet homogeneity, including identical fixed costs, guarantees an equivalent solution with the required ordering and the same objective value. It is therefore a symmetry-breaking restriction rather than a conventional valid inequality. Constraint \eqref{eq:invalid_delivery_points} fixes $w_{vdc}=0$ for delivery points not available to customer $c$ and, like \eqref{eq:product_store_compat}, is applied in preprocessing.}


\section{A Branch-and-Cut Algorithm for the \prob} \label{sec:bnc}

To effectively solve the \prob, which combines elements of vehicle routing and pickup/delivery selection, we employ a Branch-and-Cut (BnC) algorithm. This choice is justified as follows: exact methods like Branch-and-Bound (BnB) are necessary to guarantee optimality, but standard BnB can struggle with the potentially weak Linear Programming (LP) relaxations of complex formulations like ours. \mikele{BnC improves BnB by adding selected model-strengthening constraints during the search. In this paper, the term \emph{cut} denotes a constraint added through a callback; it does not imply that every strengthening used in the overall exact framework is a conventional valid inequality. The classification introduced in Section~\ref{sec:vi} applies throughout this section.} These cuts tighten the LP relaxation,
thereby improving dual bounds and potentially pruning nodes earlier.

Our BnC strategy is designed \blue{to balance the trade-off between strengthening the LP relaxation and controlling the computational overhead from handling a large number of constraints.} Adding \mikele{every strengthening family} as soon as it becomes available may make the initial LP model excessively large and slow to solve at each node of the BnB tree. Conversely, relying solely on the base formulation might lead to poor bounds and an intractably large search tree. \rev{In addition, some input instances may be semantically invalid (for example, a requested product may not be stocked by any store). Such cases are rejected in preprocessing and are not treated as formulation failures.}

\subsection{Algorithmic design: \mikele{static reductions and dynamic strengthening cuts}}

\mikele{We adopt a hybrid approach that distinguishes constraints by when they are added while retaining their mathematical classification from Section~\ref{sec:vi}:}

\begin{enumerate}
    \item \textbf{\mikele{Static strengthening constraints and reductions (added directly to the initial model):}}
    \mikele{The low-cardinality constraints are added before branching. This static set contains preprocessing fixings, dominance-based route restrictions, one conventional valid inequality, and symmetry breaking; these categories are not conflated.}
    Specifically, we include:
    \begin{itemize}
        \item \mikele{\textbf{Preprocessing fixings \eqref{eq:product_store_compat} and \eqref{eq:invalid_delivery_points}:} These data-derived variable fixings reduce the model before solution.}
        \item \mikele{\textbf{Dominance-based route restrictions \eqref{eq:route_start_store}--\eqref{eq:store_visit_logic}:} These constraints exclude pass-through visits while preserving at least one optimal solution under the triangle inequality. Constraints \eqref{eq:route_start_store} and \eqref{eq:route_end_delivery} are implemented as the equivalent arc fixings $x_{0dv}=0$ and $x_{s0v}=0$.}
        \item \mikele{\textbf{Valid depot-departure linking inequality \eqref{eq:vehicle_departure_link}:} This inequality strengthens the vehicle fixed-cost contribution to the relaxation and is added statically because it contains only $O(|V||C|)$ rows.}
        \item \mikele{\textbf{Vehicle symmetry breaking \eqref{eq:vehicle_symmetry}:} Assuming identical vehicles, this restriction orders vehicle utilization and removes equivalent vehicle-label permutations.}
    \end{itemize}

     Adding these few constraints statically is highly effective in reducing the search space and removing redundancy from the root node onward.\\


\vspace{-0.2cm}
    \item \textbf{\mikele{Dynamic strengthening constraints (generated via callbacks):}}
    \mikele{Two strengthening families are managed dynamically \textcolor{black}{to test whether separating them on demand pays off compared with adding them statically}. Their distinct mathematical status remains explicit:}
    \begin{itemize}
        \item \mikele{the projection-preserving occupancy-normalization constraints \eqref{eq:occupancy_assignment}, comprising $O(|V||C||N|)$ rows;}
        \item \mikele{the conventional valid arc-capacity inequalities \eqref{eq:arc_capacity}, comprising $O(|V||N|^2)$ rows.}
    \end{itemize}
    \mikele{\textcolor{black}{The motivation for dynamic addition is that the number of rows of these families grows with instance size, whereas only a small subset may be violated at a given search-tree node.} Both families are separated by direct enumeration: given a fractional solution $(\bar{x},\bar{z},\bar{q},\bar{\phi})$, violated members of \eqref{eq:occupancy_assignment} are identified by checking $\bar{q}_{vci} > \bar{z}_{cv}$, and violated members of \eqref{eq:arc_capacity} by checking $\sum_{c} \bar{\phi}_{vcij} > Q\,\bar{x}_{ijv}$, both in time linear in the number of candidate rows.}
\end{enumerate}

\subsection{Callback mechanism and cut management}

Our BnC implementation relies on solver callbacks, which are functions invoked by the optimization solver at specific points during the BnB process (e.g., when an LP relaxation is solved at a node and yields a fractional solution).

\begin{enumerate}
    \item \textbf{Separation routine:} When a callback is triggered by a fractional LP solution, a separation procedure is executed. This procedure checks whether the current fractional solution violates any of the dynamically managed \mikele{strengthening constraints}.

    \item \textbf{Cut addition:} If violated \mikele{strengthening constraints} are found, they are added to the LP formulation associated with the current BnB node, after which the solver re-optimizes the relaxation.

    \item \textbf{Practical control mechanisms:} To avoid excessive overhead, callback-based cut generation is restricted through simple practical limits, such as limiting the cumulative time spent in cut generation and restricting the families of cuts considered dynamically.
\end{enumerate}

Our tailored BnC algorithm therefore combines a strengthened initial formulation with callback-based generation of a selected subset of additional logical cuts. \mikele{This is a practical hybrid exact framework rather than an exhaustive separation scheme for conventional valid inequalities alone. Static preprocessing, dominance-based restrictions, valid inequalities, and symmetry breaking establish a stronger initial model, while the two high-cardinality strengthening families are generated dynamically when useful.} This design aims to improve bounds without incurring the full overhead of adding every strengthening constraint statically.

\section{An Adaptive Large Neighborhood Search (ALNS) Algorithm for the \prob} \label{sec:alns}

To efficiently address large-scale instances of the \prob, an ALNS algorithm has been developed. ALNS, \blue{originally proposed by \cite{ropke2006adaptive}, is an iterative metaheuristic that explores the solution space by repeatedly applying destroy and repair operators. Destroy operators partially ruin a current solution, while repair operators attempt to rebuild it in a more effective way. Operator selection is guided by an adaptive mechanism that rewards operators that contribute to high-quality solutions. Approaches based on this method are particularly well-suited for complex combinatorial optimization problems due to the ability of effectively navigating large solution spaces.}
In the subsequent sections, we first introduce a descriptive representation that is specifically designed to facilitate the destroy-and-repair mechanism inherent in ALNS. We then detail the initial solution strategy followed by details on destroy/repair operators, and finally detail our choices for the adaptive selection mechanism.

\subsection{Problem Representation}

\blue{A solution to \prob can be represented as a set of routes. Each route serves a subset of customers, where each customer $c \in C$ requires specific products $p \in P_c$ to be collected from stores $s \in S$ and delivered to a designated delivery point $d \in D_c$ within the time window $[e_{cd}, l_{cd}]$. Vehicles $v \in V$ are equipped with multiple compartments, each dedicated to products for a single customer, \mikele{and can simultaneously carry at most $Q$ customer orders}. The objective is to minimize the total routing cost, which is a function of both total travel time and the number of vehicles utilized.} \blue{
For the purpose of the ALNS framework, we decouple the full problem into smaller, and more manageable sets of decisions. Instead of searching for the best sequence of nodes among all possibilities, the ALNS operates by selecting a specific \emph{service configuration} for each customer and then deciding how to incorporate these configurations into vehicle routes.

A \textbf{service configuration} $\omega_c$ for a customer $c \in C$ is defined by a pair $(S'_{\omega_c}, d_{\omega_c})$, where:
\begin{itemize}
    \item $S'_{\omega_c} \subseteq S$ is a specific set of stores from which all products in $P_c$ can be collected. It is assumed that such a set $S'_{\omega_c}$ is sufficient to collect all products $p \in P_c$. Note that there might be multiple distinct sets of stores that could potentially fulfill the product requirements for $P_c$.
    \item $d_{\omega_c} \in D_c$ is the specific delivery point chosen for customer $c$ with its associated time window $[e_{c d_{\omega_c}}, l_{c d_{\omega_c}}]$.
\end{itemize}

For each customer $c \in C$, we precompute a finite set $\Omega_c$ of \emph{feasible} service configurations $\omega_c = (S'_{\omega_c}, d_{\omega_c})$. A configuration $\omega_c \in \Omega_c$ is considered feasible if picking up products $P_c$ from stores $S'_{\omega_c}$ and delivering them to $d_{\omega_c}$ within $[e_{c d_{\omega_c}}, l_{c d_{\omega_c}}]$ is possible from a temporal and location perspective, without considering vehicle routing constraints yet. This computation step effectively lists all the valid ways a customer's order can be served.

The ALNS algorithm operates by selecting one service configuration $\omega_c \in \Omega_c$ for each customer $c \in C$, and incorporating the visits to the nodes in $S'_{\omega_c} \cup \{d_{\omega_c}\}$ into a vehicle route while respecting all problem constraints (time windows, \mikele{the $Q$-compartment limit}, precedence, etc.). This approach transforms the problem from selecting arbitrary nodes to visit into selecting specific, pre-validated service configurations for customers and sequencing the required visits within routes. A solution within this ALNS framework is thus defined by the set of routes ($\mathcal{R}$), where each route serves a subset of customers.

}

\subsection{Initial Solution Construction} \label{sec:alns-first-sol}

\blue{
To generate a feasible starting point for the ALNS algorithm, we use a greedy heuristic. Instead of directly optimizing over all possible sequences of nodes, we first determine a specific service configuration for each customer, and then integrate these configurations into vehicle routes while ensuring feasibility.
We begin by initializing a set of empty routes, ensuring that the number of routes is sufficient to serve all customers in the set \(C\). \rev{In the implementation, this is done conservatively by creating one initially empty route per customer, which acts as an upper bound on the route pool during construction.} Then, for each customer \(c \in C\), we select a feasible service configuration and attempt to insert it into one of the existing vehicle routes in the current solution \(x\). The insertion is accepted only if it satisfies all problem constraints, namely vehicle capacity, time windows, and precedence relationships between pickups and deliveries. \rev{For a given customer, the constructor enumerates candidate service configurations, tests their feasible insertion into the currently available routes, and keeps the first feasible insertion encountered. Because every feasible \prob instance admits at least one temporally feasible service configuration per customer (otherwise the instance is infeasible for the MILP by constraint~\eqref{eq:cust_assignment}) and the route pool provides an empty route whenever no existing non-empty route can accommodate a request, the constructive heuristic inserts all customers. Likewise, during destroy--repair iterations, every removed request must be reinserted for a candidate solution to be accepted; consequently, every heuristic solution reported in Section~\ref{sec:experimental-results} is complete and serves all customers with no unserved requests.}
This process is repeated for each customer \(c \in C\), resulting in an initial solution \(x\) where feasible configurations are incorporated into the vehicle routes.
}

\subsection{Destroy and Repair Operators} \label{sec:alns-destroy}
Destroy and repair operators are the core components of the ALNS algorithm. They iteratively modify the current solution by removing and reinserting requests, respectively. This process aims to explore the solution space and escape local optima until a predefined termination criterion is met.

\subsubsection{Destroy Operators}
Our ALNS implementation incorporates a set of destroy operators designed to diversify the search and target specific inefficiencies within the current solution. These operators are categorized into two groups: random removal operators and store-usage based removal operators.

\begin{enumerate}[label={(\texttt{D\arabic*})}]
\blue{
\item[\texttt{(D1-D5)}] \underline{Random Removal (0–90\%)}. These five operators remove a percentage of requests uniformly sampled from one of the following intervals: [0–10\%], [10–30\%], [30–50\%], [50–70\%], and [70–90\%]. Higher removal rates promote greater diversification, while lower rates support localized exploration.}
\addtocounter{enumi}{5}
\item \underline{Single-Customer Store Removal}. This operator targets stores visited by only one customer, aiming to eliminate potential inefficiencies associated with dedicated store visits. The steps are:
\begin{enumerate}
    \item Identify stores visited by exactly one customer.
    \item Collect all requests from customers exclusively using these stores.
    \item Remove these requests from their respective routes.
    \item Update route states and request lists to reflect the removals.
\end{enumerate}

\item \underline{Low-Traffic Store Removal}. This operator identifies and removes requests associated with stores that are infrequently visited, specifically by less than 20\% of the total customers. The procedure is as follows:
\begin{enumerate}
    \item Identify stores visited by less than 20\% of the total customers.
    \item Remove all requests associated with customers using these low-traffic stores.
    \item \textcolor{black}{Update routes by removing the affected store and delivery-point visits and the corresponding requests.}
    \item Maintain solution feasibility by updating route states.
\end{enumerate}
This operator aims to improve solution efficiency by removing requests that contribute to inefficient store utilization.
\end{enumerate}

These destroy operators collectively provide a diverse set of strategies for perturbing the current solution, enabling the ALNS algorithm to effectively explore a wide range of potential solutions. \rev{We note that no destroy operator explicitly targets delivery points. The delivery-point choice is embedded in each customer's service configuration: whenever a request is removed and reinserted, its delivery point is re-optimized by the repair operators, so a dedicated delivery-point removal operator is not required.}

\subsubsection{Repair Operators} \label{sec:alns-repair}
Repair operators are responsible for reinserting the requests removed by the destroy operators back into the solution. These operators employ different heuristics to guide the reinsertion process and construct improved solutions. We utilize five repair operators, each focusing on different aspects of solution quality.

\begin{enumerate}[label={(\texttt{R\arabic*})}]
\setlength\itemsep{.1em}
    \item \underline{Random Repair}. This  operator reinserts removed requests by randomly selecting routes for each request's reinsertion. This operator promotes diversification by introducing randomness into the repair process and serves as a baseline for evaluating more sophisticated repair strategies.
    \item \underline{Earliest Time Window Repair}. This operator prioritizes requests based on their earliest time window. Requests are sorted in ascending order of their earliest feasible start time. For each request, it iterates through all feasible routes and inserts the request into the route that results in the shortest increase in total travel distance. This heuristic prioritizes time-sensitive requests and minimizes travel costs.
    \item \underline{Minimal Store Usage Repair}. This operator aims to minimize the total number of store visits in the repaired solution. For each removed request, it evaluates all feasible routes and selects the route that requires the insertion of the fewest additional store visits. This operator improves efficiency by consolidating store visits.
    \item \underline{Minimal Delivery Point Repair}. This operator seeks to minimize the number of delivery points in the repaired solution.  For each removed request, it assesses all feasible routes and selects the route that adds the fewest new delivery points. This heuristic promotes compact delivery plans.
    \item \underline{Minimal Final Time Repair}. This operator aims to minimize the route completion times. For each removed request, it evaluates all feasible routes and chooses the route that results in the smallest final route completion time after reinsertion. This operator prioritizes timely service and reduces the overall makespan of the solution.
\end{enumerate}

These repair operators, through their diverse heuristic approaches, contribute to a robust and adaptive repair mechanism within the ALNS framework, balancing diversification and intensification during the search process.

\subsection{Adaptive Operator Selection Mechanism}\label{sec:alns-adaptive-mechanism}
Our ALNS algorithm incorporates an adaptive mechanism to dynamically adjust the selection probabilities of destroy and repair operators based on their historical performance. This mechanism consists of an operator selection scheme and an acceptance criterion, working in concert to balance exploration and exploitation.

\subsubsection*{Selection Criterion} \label{sec:sel_rw}
Operator selection is governed by a Roulette Wheel (RW) mechanism. The probability of selecting an operator is proportional to its associated weight. Let \( w_m \) represent the weight of operator \( m \). \textcolor{black}{These weights are dynamically updated after each iteration to reflect the recent performance of each operator. After iteration \( i \), the weight of each operator \( m \) that was applied at least once during the iteration (i.e., with $\theta_m^{(i)} > 0$; weights of unused operators remain unchanged) is updated as follows:}
\[
w_m^{(i)} = w_m^{(i-1)} \cdot (1 - \rho) + \rho \cdot \frac{\pi_m^{(i)}}{\theta_m^{(i)}},
\]
where:
\begin{itemize}
\item \( \rho \in [0, 1] \) is the reaction factor, controlling the influence of recent performance on the operator weight. A higher \( \rho \) gives more weight to recent performance.
\item \( \pi_m^{(i)} \) is the cumulative score accumulated by operator \( m \) during iteration \( i \).
\item \( \theta_m^{(i)} \) is the number of times operator \( m \) was selected and applied during iteration \( i \).
\end{itemize}

\blue{
The cumulative score \( \pi_m^{(i)} \) is calculated by summing the scores \( \sigma \) awarded for each outcome resulting from the application of operator \( m \) during iteration \( i \), where \( \sigma = 3 \) if a new global best solution is found, \( \sigma = 2 \) if the current solution is improved, \( \sigma = 1 \) if the solution is accepted but does not improve the current one, and \( \sigma = 0.8 \) if the solution is rejected.
}

These predefined scores incentivize the selection of operators that lead to better solutions, guiding the search towards promising regions of the solution space.

\subsubsection*{Acceptance Criterion} \label{sec:acc_sa}
The acceptance of a newly generated solution \( s' \) is determined by a Simulated Annealing (SA) acceptance criterion. Given the objective function value \( f(s) \) for solution \( s \) and the temperature \( T^{(t)} \) at iteration \( t \), the probability of accepting \( s' \) is:

\[
P_{\text{accept}}(s') =
\begin{cases}
1, & \text{if } f(s') < f(s), \\
\exp\left(-\frac{f(s') - f(s)}{T^{(t)}}\right), & \text{if } f(s') \geq f(s).
\end{cases}
\]

\blue{The temperature \( T^{(t)} \) is iteratively reduced starting from an initial temperature \( T^{(0)} \). At each iteration $t$ (beginning with $t=0$), the temperature \( T^{(t)} \) is updated to \( T^{(t+1)} \) using the exponential cooling schedule:}
\[
T^{(t+1)} = T^{(t)} \cdot (1 - \epsilon),
\]
\blue{where \( \epsilon \) is the cooling rate $(0< \epsilon <1)$. This process continues for a specified number of iterations, or until a final temperature \( T^{(final)} \) is reached}.

The cooling schedule starts with a high probability of accepting worse solutions to encourage exploration, then gradually lowers this probability as the temperature drops, focusing the search on promising areas. \rev{The parameter values used for the adaptive layer (scores, reaction factor) and for the acceptance criteria in all experiments are reported in Table~\ref{tab:parameters}.}

\subsection{An ALNS Algorithm within a Parallelized Framework (pALNS) for the \prob} \label{sec:palns}

In the development of our ALNS approach, one has to focus both on designing efficient destroy and repair operators to smartly navigate the solution space and on choosing appropriate components for the adaptive part of the algorithm. In our case, following clear trends in the literature \citep{surveyalns}, we decided to implement our ALNS in an SA framework and use RW as a logic for the next operator selection.

However, the performance of the ALNS framework is highly sensitive not just to the individual components, but to the specific pairing of the acceptance criterion and the operator selection mechanism \citep{santini2019, reijnen2024, john2024}. While the chosen $\mathrm{RW}\mbox{--}\mathrm{SA}$ configuration represents a common and often effective baseline \citep{surveyalns}, it is by no means guaranteed to be most efficient. Alternative acceptance criteria, such as Record-to-Record Travel (RRT) \citep{dueck1993}, offer a distinct non-monotonic search behavior. Similarly, the operator selection logic could employ methods derived from Multi-Armed Bandit (MAB) theory, such as traditional context-free MAB strategies (like UCB1 or $\epsilon_{\text{MAB}}$-greedy) \citep{han2024ucbmab, mabwiser2021} or the more recent $\alpha$-UCB
\citep{hendel2021},
which provide potentially more sophisticated approaches to managing the exploration-exploitation trade-off in operator choice compared to the simpler RW. 

Predicting a priori which specific pairing (e.g., $\mathrm{RW}\mbox{--}\mathrm{SA}$, $\alpha\text{-UCB}\mbox{--}\mathrm{SA}$, $\mathrm{RW}\mbox{--}\mathrm{RRT}$, $\mathrm{MAB}\mbox{--}\mathrm{RRT}$, etc.)  yields the best results for a given problem instance or class of instances is inherently difficult due to complex interactions. Empirically evaluating these distinct combinations sequentially requires substantial runtime, potentially becoming a major bottleneck in the algorithm design and tuning process. This challenge strongly motivates the development of a parallel algorithm. 
Rather than conducting lengthy sequential trials, we can concurrently execute multiple independent ALNS instances on different processor cores. Each instance can be configured with a unique pairing drawn from the candidate sets \textcolor{black}{$\{$SA, RRT$\}$} for acceptance and \textcolor{black}{$\{$RW, traditional MAB, $\alpha$-UCB$\}$} for operator selection. This parallel exploration allows for a rapid comparative assessment of these key strategy combinations within a significantly reduced wall-clock timeframe. By effectively taking advantage of the available parallel hardware, we can accelerate the discovery of superior adaptive mechanism configurations, thereby increasing the likelihood of finding higher-quality solutions without extending the overall experimental duration or requiring additional computational investment beyond utilizing existing parallel capabilities.

To this end, we implemented and tested three distinct selection strategies:
\begin{enumerate}[label={(\texttt{S\arabic*})}]
    \item \textbf{Multi-armed bandit (MAB) Selector} \blue{(see Appendix \ref{appendix:sel_acc})}

    \item \textbf{Roulette Wheel (RW)} \blue{(see Appendix \ref{appendix:sel_acc}, and Section \ref{sec:sel_rw})}

    \item \textbf{$\alpha$-UCB Bandit Scheme} \blue{(see Appendix \ref{appendix:sel_acc})}

\end{enumerate}

We also incorporated two prominent acceptance strategies into the algorithm:
\begin{enumerate}[label={(\texttt{A\arabic*})}]
    \item \textbf{Simulated Annealing (SA)} \blue{(see Appendix \ref{appendix:sel_acc}, and Section \ref{sec:acc_sa})}

    \item \textbf{Record-to-Record Travel (RRT)} \blue{(see Appendix \ref{appendix:sel_acc})}
\end{enumerate}

\begin{figure}[h!]
    \centering
    \includegraphics[width=0.4\textwidth]{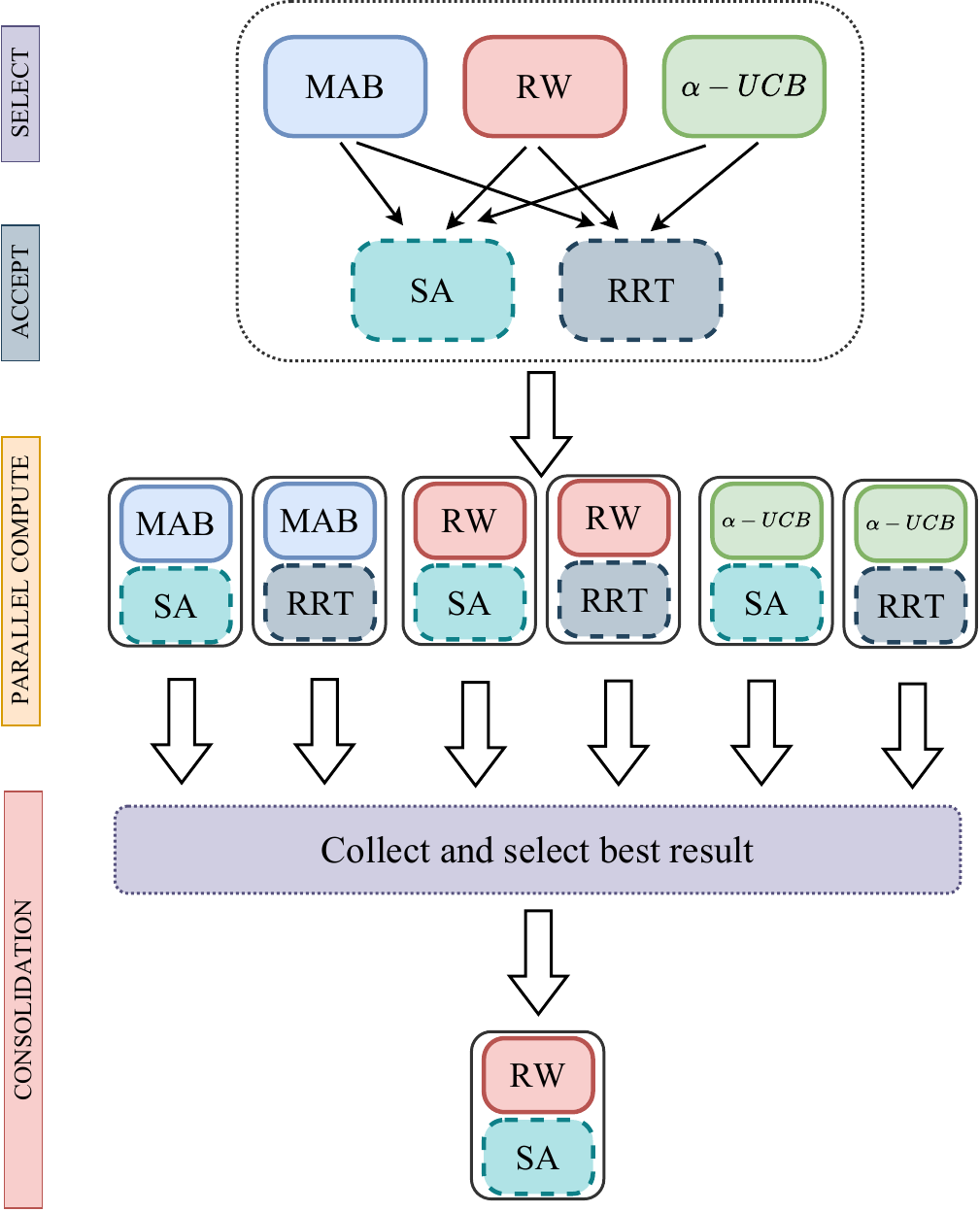}
    \caption{pALNS diagram, illustrating parallel workers with different strategies.}
    \label{fig:pALNS}
\end{figure}

The selection and acceptance strategies are parameterized and calibrated based on preliminary experiments to ensure practical relevance and performance reliability.
The proposed parallelized ALNS (pALNS) employs a process-based architecture, where multiple worker processes independently execute ALNS instances, each initialized with distinct combinations of selection and acceptance strategies. For example, one process might use MAB selector with SA, while another employs $\alpha$-UCB with RRT, as shown in Figure \ref{fig:pALNS}. This systematic exploration of strategy combinations across processes ensures broad coverage of the search landscape and different heuristic behaviors. \rev{In the implementation used for our computational study, the parallel phase evaluates the six combinations obtained by crossing three operator-selection rules (RW, MAB, and $\alpha$-UCB) with two acceptance criteria (SA and RRT), executed through a process-based multi-worker scheme.}

Each process operates independently, using its assigned strategies to navigate the solution space. Parallelization accelerates computation by reducing wall-clock time and, at the same time, diversifies search paths, reducing the risk of premature convergence to a suboptimal local minimum and increasing the likelihood of identifying high-quality solutions. The probabilistic nature of selection strategies, such as the $\epsilon_{\text{MAB}}$-greedy policy used in our MAB selector and weighted probabilities in RW, improves adaptability by dynamically responding to operator performance. Meanwhile, the acceptance criteria maintain a balance between intensification and diversification. After a predefined termination condition (e.g., time limit or iteration count) is met for the parallel execution phase, the results are consolidated to identify the best-performing solution across all processes. This solution serves as the starting point for a final centralized ALNS run, potentially refining the best solution found during the parallel exploration phase, using the common $\mathrm{RW}\mbox{--}\mathrm{SA}$ strategy. \blue{This final phase conducts a targeted refinement: while $\mathrm{RW}\mbox{--}\mathrm{SA}$ is indeed one of the parallel strategies, it now operates on the most promising solution discovered across all parallel paths, benefiting from the collective effort of diverse search trajectories. The combined effort provided by the parallel exploration informs this final optimization stage, allowing it to focus on the most promising region of the solution space.} \textcolor{black}{In the computational study of Section~\ref{sec:experimental-heuristics}, pALNS and DRL-pALNS are evaluated against the sequential methods under an equal aggregate CPU-time budget by scaling their wall-clock limits according to their active worker count, so that parallelization is assessed both for solution quality at equal CPU effort and for wall-clock speedup.}
By combining different selection and acceptance strategies within a parallel framework, the proposed algorithm achieved better results in preliminary experiments, compared to single-strategy ALNS runs. The complete details on the experiments  performed on our extensive set of instances are given in Section \ref{sec:experimental-results}.

\section{Deep Reinforcement Learning Hyperheuristic (DRLH) for the \prob} \label{sec:drlh}

Our ALNS algorithm, as described in Section \ref{sec:alns}, operates by iteratively selecting destroy and repair operators to modify a solution, with the goal of escaping local optima and exploring diverse regions of the solution space. The choice of operators is typically guided by a heuristic scoring mechanism (like RW or MAB, as described in the previous section) that adapts based on their past performance. However, this approach may fail to capture complex interactions between operators, the problem instance characteristics, and the search trajectory history, leaving room for improvement in selecting the most effective operator combinations at each iteration. To address this possible limitation, we propose integrating a component that uses Deep Reinforcement Learning (DRL) to dynamically learn and select the best combinations of destroy-repair operators at each iteration. By training the DRL model on representative problem instances, the algorithm can develop a deeper understanding of the interplay between operators and problem characteristics, enabling more informed decisions.

\subsection{Background and Algorithm Design} \label{sec:drlh-background}
The application of DRL to combinatorial optimization problems has recently gained much attention. \cite{hottung2022} proposed a DRL-based approach within a large neighborhood search framework to generate heuristics for reconstructing partially destroyed routes in the CVRP. Similarly, \cite{lu2020A} utilized a DRL agent to select low-level heuristics, also applied to solving the CVRP. While such machine learning-based methods offer faster solution times after training, they generally fail to match the solution quality provided by classical operations research (OR) methods.
To address these limitations, \cite{reijnen2024} and \cite{kallestad2023} both introduce hybrid machine learning-OR approaches that combine DRL with ALNS. \cite{reijnen2024} develop a Deep Reinforced Adaptive Large Neighborhood Search (DR-ALNS), which integrates a DRL agent into the ALNS framework to dynamically select the most effective destroy and repair operators, configure the destroy severity parameter imposed on the destroy operators, and set the acceptance criteria value within the ALNS framework. Similarly, \cite{kallestad2023} propose an algorithm entitled Deep Reinforcement Learning Hyperheuristic (DRLH). This approach uses a trained DRL agent to select the most effective pair of destroy-repair heuristics at each iteration. These two approaches aim to be general in the training and adaptable to solve different combinatorial optimization problems and show initial promising results in both articles.

Following the structure of these works, we design an algorithm that, similar to DRLH, integrates a DRL agent into the ALNS framework to dynamically select the most effective destroy and repair operators at each iteration. The algorithm is designed to learn from the interactions between operators and problem instances, adapt to changing problem characteristics, and improve solution quality over time. Our version of the DRLH algorithm consists of two main parts: the DRL trained policy model and the underlying ALNS structure (operators, solution representation, acceptance criteria) described in the previous sections, where the DRL policy substitutes the traditional adaptive operator selection mechanism. \blue{In the following Section \ref{sec:drlh-training}, we detail the policy training process, the state representation, action space, reward function, and the final design of the complete algorithm.}

\subsection{Policy Training Methodology}\label{sec:drlh-training} 

The adaptive operator selection mechanism within the DRLH framework is trained using a policy gradient approach, \rev{implemented in our code as a PPO-inspired clipped policy-update scheme}, \citep{schulman2017}. PPO is selected for its demonstrated empirical performance, stability during training, and inherent suitability for optimizing policies in complex decision spaces. 
The core objective of the training process is to learn an optimal policy, denoted as \( \pi^* \), which maps the current state of the optimization process to a probability distribution over the available actions (destroy-repair operator pairs).
\blue{This policy is iteratively refined to maximize the expected cumulative discounted reward, formally expressed as maximizing $\mathbb{E}_{\tau \sim \pi_\theta} \left[ \sum_{t=0}^{T} \gamma^t R_t \right]$, where $\tau$ represents a trajectory generated by following policy $\pi_\theta$, $\gamma \in [0, 1]$ is a discount factor, and $R_t$ is the reward obtained at time step $t$.
The reinforcement learning problem is formulated using the standard Markov Decision Process (MDP) components: state space, action space, and reward function. Each component is carefully designed to facilitate learning an effective heuristic control policy.}

\begin{itemize}
    \item \textbf{State representation (\( \mathcal{S} \))}: The state \( \mathcal{S}_t \) at iteration \( t \) encapsulates the information necessary for the agent to make informed decisions. \textcolor{black}{It provides a compact summary of the current optimization dynamics.} In our implementation, the state is a structured representation containing the following features:
    \begin{itemize}
        \item \( \texttt{current\_objective} \): The objective function value \( f(x_t) \) of the current solution \( x_t \).
        \item \( \texttt{prev\_objective} \): The objective function value \( f(x_{t-1}) \) of the solution at the previous iteration.
        \item \rev{\( \texttt{best\_objective} \): The objective function value \( f(x^*) \) of the best solution found so far.}
        \item \rev{\( \texttt{progress} \): The normalized search progress, i.e., the fraction of the step or time budget consumed.}
        \item \( \texttt{improvement\_ratio} \): The relative improvement, e.g., \( (f(x_{t-1}) - f(x_t)) / f(x_{t-1}) \) if minimizing and \( f(x_{t-1}) > 0 \).
        \item \( \texttt{context} \): A feature vector summarizing solution characteristics (total distance, number of routes, and number of served requests, where all customers are served in every complete solution). This provides broader context beyond the immediate objective value.
        \item \( \texttt{iteration} \): The current iteration count \( t \).
        \item \( \texttt{temperature} \): The current temperature parameter \( T_{SA} \) if Simulated Annealing (SA) or a similar mechanism is used for acceptance.
        \item \( \texttt{no\_improvement} \): A counter tracking iterations since the last improvement in the best-found solution \( x^* \).
        \item \( \texttt{prev\_k\_actions} \): A history of the \( k \) most recent actions taken, represented categorically or via embeddings.
        \item \( \texttt{last\_action} \): The specific action \( A_{t-1} \) taken in the previous iteration.
    \end{itemize}
    This \textcolor{black}{state vector} \( \mathcal{S}_t \) serves as the input to the policy network at each step \( t \), providing a \textcolor{black}{compact} basis for decision-making. \rev{In the current implementation, the queried state is encoded through 11 scalar features: current objective value, best objective value, normalized search progress, improvement ratio, an aggregated context descriptor, previous objective value, temperature-related information, iteration count, no-improvement counter, a compact summary of previous actions, and the last selected action.} \textcolor{black}{As a design trade-off for fast policy evaluation, this compact representation relies on aggregate search descriptors (including raw objective values alongside scale-free features) and does not explicitly encode detailed route-level structural information}

    \item \textbf{Action space (\( \mathcal{A} \))}: The action space \( \mathcal{A} \) is discrete and consists of all valid combinations of destroy and repair operators available within the heuristic framework. An action \( A_t \in \mathcal{A} \) corresponds to selecting a specific pair \( (a_{destroy}, a_{repair}) \). The agent's policy \( \pi_\theta \) determines the probability of selecting each action \( A_t \) based on the observed state \( \mathcal{S}_t \).

    \item \textbf{Reward function (\( R \))}: The reward function \( R(\mathcal{S}_t, A_t, \mathcal{S}_{t+1}) \) provides the learning signal that guides the policy optimization. It quantifies the immediate desirability of executing action \( A_t \) in state \( \mathcal{S}_t \), leading to state \( \mathcal{S}_{t+1} \). Our reward function is designed to directly incentivize improvements in solution quality relative to both the current solution \( x_t \) and the best-known solution \( x^* \). Let \( x'_t \) be the solution obtained after applying action \( A_t \) to \( x_t \). Let \( x_{t+1} \) be the solution accepted for the next iteration. The reward \( R_t \) is assigned based on the outcome of action \( A_t \) as follows (assuming minimization):
    \begin{itemize}
        \item If \( f(x'_t) < f(x^*) \): The action resulted in a new best-found solution. Update \( x^* \leftarrow x'_t \). Reward \( R_t = 5 \).
        \item If \( f(x^*) \leq f(x'_t) < f(x_t) \): The action improved the current solution but did not yield a new global best. Reward \( R_t = 3 \).
        \item If \( f(x'_t) = f(x_t) \) and \( x'_t \) is accepted (i.e., \( x_{t+1} = x'_t \)): The action resulted in a solution of equivalent quality that was accepted (e.g., diversification). Reward \( R_t = 1 \).
        \item If \( f(x'_t) > f(x_t) \) and \( x'_t \) is accepted (e.g., by SA criteria, \( x_{t+1} = x'_t \)): The action resulted in a worse solution that was accepted. Reward \( R_t = 0 \).
        \item If \( x'_t \) is rejected (i.e., \( x_{t+1} = x_t \) and \( f(x'_t) \ge f(x_t) \)): The action yielded a worse or equal solution that was not accepted. Reward \( R_t = 0 \).
    \end{itemize}
    This structured reward scheme, inspired by \cite{kallestad2023}, encourages finding improving moves, strongly rewards finding new best solutions, and provides nuanced feedback for other outcomes. This signal is crucial for the PPO algorithm to learn which state-action pairs lead to long-term objective improvement.

\end{itemize}

\blue{\underline{Policy model}}:
The policy \( \pi_\theta \), \blue{which defines the agent's decision-making behavior, is represented by a Multi-Layer Perceptron (MLP) neural network} parameterized by weights \( \theta \). \rev{More precisely, the implemented policy network uses a single hidden layer with 256 neurons, followed by a softmax output over the destroy--repair action pairs.}
\blue{At each decision step, the network receives the current state vector \( \mathcal{S}_t \) as input and outputs a probability distribution over the discrete set of available actions \( \mathcal{A} \). This means that, given a state \( s \), the probability of selecting a particular action \( a \in \mathcal{A} \) is expressed as:}
\[
\pi_\theta(a|s) = \Pr\{A_t = a | \mathcal{S}_t = s; \theta\}.
\]

This stochastic \blue{formulation of the} policy allows the agent to naturally balance exploration (trying different operator pairs) and exploitation (selecting pairs known to be effective) based on the learned \blue{action} probabilities.

\blue{\underline{Training process}}:
\blue{
To train the policy network, we use Proximal Policy Optimization (PPO), a reinforcement learning algorithm specifically designed to update policies in a stable and efficient manner. PPO is an \emph{on-policy} method, meaning that the agent collects new experience (trajectories) using its current policy \( \pi_\theta \), and then uses that same data to adjust and improve the policy.
The training loop for PPO consists of three main stages, described below: (i) data collection (rollout phase), (ii) advantage estimation, and (iii) policy update.}

\begin{enumerate}
    \item \textbf{Data collection (rollout phase)}:
    \blue{
    In each training iteration, the agent interacts with the optimization environment by attempting to solve a specific problem instance. This interaction, called an episode, consists of a sequence of steps, either for a fixed number of steps \( T_{\text{steps}} \) or until a termination condition is met. At each step \( t \), the agent observes the current state \( \mathcal{S}_t \), samples an action \( A_t \) from its policy \( \pi_\theta(\cdot|\mathcal{S}_t) \), and executes the corresponding destroy-repair operators associated with that action. As a result, the environment transitions to a new state \( \mathcal{S}_{t+1} \), and the agent receives a reward \( R_t \) that measures the immediate quality of the new solution. These sequential interactions generate trajectories, that is, recorded sequences of \((\mathcal{S}_t, A_t, R_t, \mathcal{S}_{t+1})\), which are then used for training the policy. Each collected trajectory is denoted by \[ \tau = \{(\mathcal{S}_t, A_t, R_t, \mathcal{S}_{t+1})\}_{t=0}^{T_{\text{steps}}-1}.\]
}
\vspace{-0.5cm}
    \item \textbf{Advantage estimation}:
    \blue{Once the trajectories have been collected, PPO computes an advantage estimate \( \hat{A}_t \) for each time step. The advantage quantifies how much better (or worse) the taken action \( A_t \) turned out to be compared to what was expected simply by being in state \( \mathcal{S}_t \).
    In practice, the advantage is often estimated using a separate value function (also called a critic), which predicts the expected cumulative reward starting from a given state. To improve the quality and stability of these estimates, PPO commonly employs Generalized Advantage Estimation (GAE) \citep{schulman2016gae}, a technique that balances bias and variance when computing advantages based on rewards and value predictions. This results in more reliable signals for guiding the policy update step.}

    \item \textbf{Policy update}: \blue{To improve the policy, PPO adjusts the parameters \( \theta \) by performing stochastic gradient ascent on a carefully designed objective function. Instead of directly maximizing the expected cumulative reward, which can be unstable, PPO uses a surrogate objective, a modified function that is easier and safer to optimize. The core idea is to limit how much the policy is allowed to change during each update. This is achieved using a clipped objective:}

    \[ L^{CLIP}(\theta) = \hat{\mathbb{E}}_t \left[ \min \left( r_t(\theta) \hat{A}_t, \ \text{clip}(r_t(\theta), 1-\epsilon_{\text{clip}}, 1+\epsilon_{\text{clip}}) \hat{A}_t \right) \right] \]

    where \( r_t(\theta) = \frac{\pi_\theta(A_t|\mathcal{S}_t)}{\pi_{\theta_{old}}(A_t|\mathcal{S}_t)} \) \blue{measures how much the probability of taking action \( A_t \) in state \( \mathcal{S}_t \) has changed compared to the old policy.}
    \blue{The term \( \hat{A}_t \) represents the estimated advantage of action \( A_t \) at time \( t \), and \( \epsilon_{\text{clip}} \) is a small hyperparameter (typically around 0.2) that controls the allowed range of changes.
    The clipping mechanism ensures that the updated policy does not deviate too drastically from the old one, which helps stabilize the learning process. The expectation \( \hat{\mathbb{E}}_t \) denotes an average over the batch of transitions collected during the rollout phase (i.e., the set of observed states, actions, rewards, and next states). Typically, PPO performs several optimization passes (epochs) over the collected batch before proceeding to the next round of data collection. This iterative process gradually improves the policy while maintaining reliable and stable updates.}

\end{enumerate}

Training proceeds over multiple episodes, each typically corresponding to solving a different problem instance drawn from a diverse training set. This exposure to various problem structures is crucial for learning a policy \( \pi_\theta \) that generalizes well to unseen instances. The overall goal is to find policy parameters \( \theta^* \) that yield the optimal policy \( \pi^* \), maximizing the expected cumulative reward across a wide range of problems. \blue{A detailed pseudocode on the DRLH policy training procedure is provided in Appendix \ref{appendix:drlh_train}}\rev{, and the PPO hyperparameters and network configuration used in our experiments are listed in Table~\ref{tab:parameters}}. The strength of this DRLH approach lies in its ability to learn complex, state-dependent control strategies automatically from interaction data. The resulting policy \( \pi^* \) can potentially outperform traditional, fixed heuristic strategies by dynamically adapting the operator selection based on the search progress and solution characteristics. This adaptivity can lead to improved solution quality and robustness across diverse problem instances, including those significantly different from the ones encountered during the training phase.

\subsection{\blue{From ALNS to DRLH: A Trained Policy Instead of Adaptive Mechanism}}\label{sec:drlh-preliminary}
\blue{
We adapt our ALNS algorithm implementation to update and store in the solution state the necessary information to properly query the trained DRL policy. This integration allows the DRL agent to use the rich state information from the ALNS to select the next operator pair. We define all possible destroy-repair operator pairs as the action space, and the state representation is updated at each iteration to reflect the current state of the optimization process. The reward function is designed to incentivize the agent to select operator pairs that lead to improved solutions, ensuring that the agent learns to make effective decisions. The generic flow of our DRLH approach (when running the trained policy) is shown in Algorithm \ref{alg:drlns}. The algorithm starts by initializing the solution and loading the pre-trained DRL agent (policy $\pi^*$). At each iteration, the agent selects a destroy-repair operator pair based on the current state of the solution by sampling from $\pi^*(a|\mathcal{S}_t)$. The selected operators are applied to the solution, and the resulting solution is evaluated using an acceptance criterion (e.g., SA). This process continues until a stopping criterion is met, at which point the best solution found is returned.

\begin{algorithm}[h!] 
\footnotesize
    \caption{DRLH Algorithm (Execution Phase)}
    \label{alg:drlns}
    \begin{algorithmic}[1] 
    \State {\bf init} = \textnormal{Initial\_constructor()}
    \State {\bf H} = \textnormal{Get\_heuristics()} \Comment{Set of operator pairs (actions)}
    \State $x_{best} = x = init$
    \State Load trained DRL policy $\pi^*$
    \While{stop criterion not met}
        \State $x' = x$
        \State Get current state $\mathcal{S}_t$
        \State Select destroy-repair operator pair $a = (a_{destroy}, a_{repair})$ using DRL policy $\pi^*(a|\mathcal{S}_t)$
        \State Apply destroy operator $a_{destroy}$ to $x'$
        \State Apply repair operator $a_{repair}$ to $x'$
        \If{$f(x') < f(x_{best})$} $x_{best} = x'$ \EndIf
        \If{accept($x', x$) // e.g., using SA} $x = x'$ \EndIf
        \State Update state components for next iteration (e.g., temperature, iteration count, etc.)
    \EndWhile
    \State {\bf return} $x_{best}$
    \end{algorithmic}
\end{algorithm}

The DRL agent replaces the adaptive operator selection mechanism of the \textcolor{black}{sequential} ALNS (sALNS) described earlier in Section \ref{sec:alns}, \rev{while the acceptance decision is still handled by the SA criterion, as shown in the algorithm above}. The set of destroy-repair heuristics is generated using the \textcolor{black}{Get\_heuristics} function, as shown in Algorithm \ref{alg:gen_h}. This function creates a set of heuristics by combining all possible destroy and repair operators.

\begin{algorithm}[h!]
\footnotesize
    \caption{Function Get\_heuristics()}
    \label{alg:gen_h}
    \begin{algorithmic}[1] 
    \State {\bf H} = $\left\{ \right\}$
    \For{each destroy $d$ in $\mathcal{O}^{-}$}
        \For{each repair $r$ in $\mathcal{O}^{+}$}
            \If{pair $(d, r)$ is valid (e.g., respects coupling matrix)}
                \State Define heuristic $h$ as the pair $(d, r)$
                \State Add $h$ to $H$
            \EndIf
        \EndFor
    \EndFor
    \State {\bf return} $H$ \quad // Set of possible actions for the DRL agent
    \end{algorithmic}
\end{algorithm}


It is important to acknowledge that the performance of DRLH is intrinsically linked to the policy learning process and therefore highly influenced by the way the policy is trained.  Given the scope of this study and practical constraints on available computing resources and time, we opted to focus on training smaller and faster models. In our preliminary experiments, we compared sALNS and DRLH allowing each algorithm to run for 100 iterations or 10 seconds (whichever comes first) on a representative set of instances of various sizes. \rev{In these short runs, DRLH improved rapidly from poor starting solutions and occasionally reached markedly better objective values than sALNS, while its median performance was comparable on the small instances.}

\rev{These preliminary observations motivated using the learned policy as a fast \emph{initialization} component within our parallel strategy (as described in Section \textcolor{black}{\ref{sec:drl-palsn}}), rather than as a standalone solver: its apparent strength lies in quickly identifying promising regions of the solution space early in the search. As the full comparison in Section \ref{sec:experimental-heuristics} confirms, the standalone DRLH is not competitive with the parallel methods over longer runs, which is consistent with this interpretation.}

}

\subsection{A Parallelized ALNS Algorithm enriched with a DRLH for the \prob} \label{sec:drl-palsn}

Based on the structure of the pALNS described in Section \ref{sec:palns} and the performance characteristics of the DRLH described in Section \ref{sec:drlh-preliminary}, we propose a hybrid algorithm, \blue{named} DRL-pALNS. This approach takes advantage of the DRLH component not as a parallel worker, but as an initial phase to generate a high-quality starting solution for the subsequent pALNS execution. \rev{In the implementation used for the experiments, this hybridization is operationalized through an explicit time split: a first short DRLH phase is followed by a longer pALNS phase, itself composed of a parallel exploration stage and a final centralized refinement stage.} The core justification for this sequential, two-phase approach is to combine the potential rapid convergence of DRLH with the robust, diversified search of pALNS:

\begin{enumerate}
    \item \textbf{Using DRLH for rapid initial improvement:} As indicated by the preliminary results (Section \ref{sec:drlh-preliminary}), \textcolor{black}{the DRLH component can find good solutions quickly}, particularly on complex instances. Its learned policy might allow it to make more informed operator choices early in the search, effectively navigating towards promising regions and \textcolor{black}{avoiding unproductive parts of the feasible region} more efficiently than a standard constructive heuristic or a randomly initialized ALNS. We allocate a fixed, limited time budget (or iteration count) specifically for this DRLH phase.

    \item \textbf{Providing a strong start for pALNS:} The best solution obtained from the initial DRLH phase serves as the common starting point for all parallel worker processes within the pALNS framework. Starting the parallel exploration from a potentially high-quality solution, rather than a naive one, can significantly benefit the pALNS phase. It may lead to faster convergence towards better solutions within the allocated time for the parallel phase and potentially allow the diverse strategies within pALNS to refine an already good solution rather than spending time reaching that level of quality.

    \item \textbf{Using pALNS for robustness and diversification:} After the DRLH initialization phase, the pALNS framework takes over. By running multiple ALNS instances with different strategy combinations (e.g., $\mathrm{RW}\mbox{--}\mathrm{SA}$, $\mathrm{MAB}\mbox{--}\mathrm{RRT}$, $\alpha\text{-UCB}\mbox{--}\mathrm{SA}$) in parallel, pALNS provides robustness. Even if the DRLH initial solution is trapped in a local optimum or is not ideal for certain instance types where DRLH underperforms, the diverse strategies running in parallel within pALNS increase the chances of escaping such optima and finding better solutions. This phase effectively complements the targeted search of DRLH with broad exploration.

    \item \textbf{Structured time allocation:} This hybrid approach allows for a structured allocation of computational effort. A small portion of the total time budget is dedicated to the DRLH initialization, capitalizing on its potential for quick gains. The majority of the time is then spent on the pALNS phase, taking advantage of parallel processing for thorough and diverse exploration starting from the improved initial solution.
\end{enumerate}

\begin{figure}[h]
    \centering
    \includegraphics[width=0.7\textwidth]{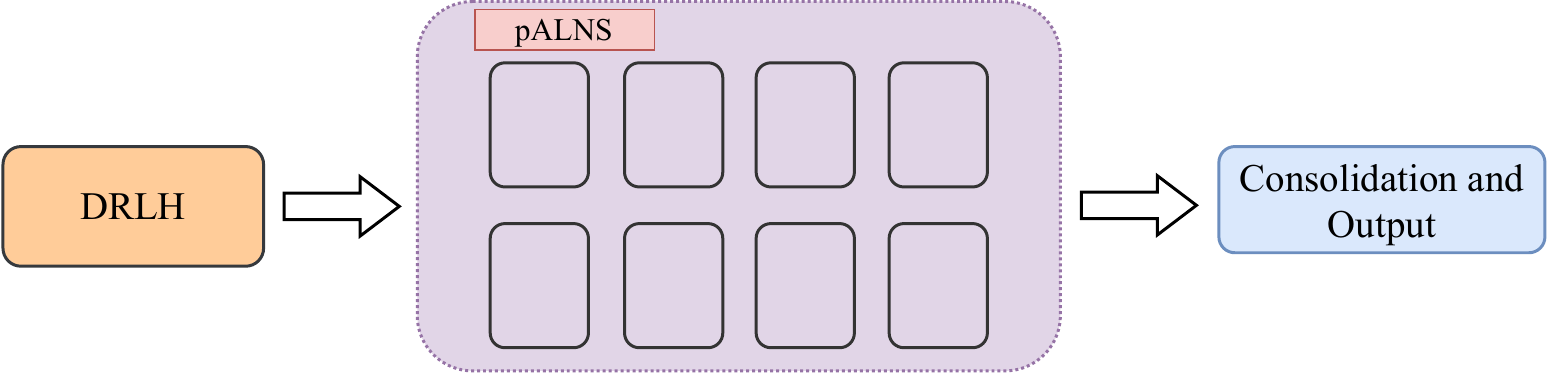}
    \caption{Generic illustration of the structure of DRL-pALNS.}
    \label{fig:drl-palns-flow}
\end{figure}

The overall procedure of our DRL-pALNS is outlined in Algorithm \ref{alg:drl-palns-revised} and illustrated in Figure \ref{fig:drl-palns-flow}. First, an initial solution is generated (e.g., using a simple constructor). Then, the DRLH algorithm (Algorithm \ref{alg:drlns}) is executed starting from this solution for a predefined short duration \( t_{DRLH} \) or a fixed number of iterations \( k_{DRLH} \), yielding the best solution found, \( x_{DRLH}^* \). This solution \( x_{DRLH}^* \) is then used to initialize all parallel worker processes of the pALNS framework. These workers, each employing a different ALNS strategy combination, run concurrently for the remaining time budget \( T_{pALNS} \) \rev{(the time split used in our experiments is reported in Table~\ref{tab:parameters})}. \textcolor{black}{The best solution across the workers is then refined by a final centralized RW--SA run of duration $t_{refine}$ and returned.}

\begin{algorithm}[h!]
    \caption{DRL-pALNS Hybrid Algorithm}
    \footnotesize
    \label{alg:drl-palns-revised}
    \begin{algorithmic}[1]
        \Require Problem Instance $I$, Total time limit $T_{total}$, DRLH time limit $t_{DRLH}$, Refinement time limit $t_{refine}$, Trained DRL policy $\pi^*$, Set of pALNS configurations $\mathcal{G} = \{g_1, \dots, g_n\}$
        \Ensure Final best solution $x_{final}^*$

        \Statex \textbf{// Phase 1: DRL Heuristic Execution}
        \State $x_{init} \leftarrow \text{Initial\_constructor}(I)$
        \State $x_{DRLH}^* \leftarrow \text{Execute\_DRLH}(x_{init}, \pi^*, \text{StopAfterTime}(t_{DRLH}))$ \Comment{Run DRLH (Alg. \ref{alg:drlns}) for $t_{DRLH}$}

        \Statex \textbf{// Phase 2: Parallel ALNS Search}
        \State $T_{pALNS} \leftarrow \max(0, T_{total} - t_{DRLH} - t_{refine})$ \Comment{Calculate remaining time for pALNS}
        \State $Results \leftarrow \emptyset$
        \If{$T_{pALNS} > 0$}
            \State \textbf{parfor} $i = 1$ to $n$ \textbf{do} \Comment{Execute $n$ ALNS workers concurrently}
                \State Let $g_i$ be the $i$-th configuration from $\mathcal{G}$.
                \State $x_i^* \leftarrow \text{Execute\_ALNS\_Worker}(x_{DRLH}^*, g_i, \text{StopAfterTime}(T_{pALNS}))$
                \State Add $x_i^*$ to $Results$ \Comment{Collect best solution from worker $i$}
            \State \textbf{end parfor}
            \State Wait for all parallel workers to complete.
            \State $x_{parallel}^* \leftarrow \arg \min_{x \in Results} f(x)$ \Comment{Select best overall from parallel runs}
        \Else
             \State $x_{parallel}^* \leftarrow x_{DRLH}^*$ \Comment{Skip pALNS if no time}
        \EndIf

        \Statex \textbf{// Phase 3: Final Refinement}
        \If{$t_{refine} > 0$}
            \State Let $g_{refine}$ be the predefined refinement configuration (e.g., (SA, RW))
            \State $x_{final}^* \leftarrow \text{Execute\_Single\_ALNS}(x_{parallel}^*, g_{refine}, \text{StopAfterTime}(t_{refine}))$ \Comment{Refine best pALNS solution}
        \Else
             \State $x_{final}^* \leftarrow x_{parallel}^*$ \Comment{Use pALNS best if no refinement time}
        \EndIf

        \State \textbf{return} $x_{final}^*$
    \end{algorithmic}
\end{algorithm}

\newpage
\section{Experimental results} \label{sec:experimental-results}

In this section, we perform a detailed and extensive computational study to evaluate and compare the performance of the proposed solution approaches and gain insights on their strengths and weaknesses. We first describe the instance generation strategy and the experimental setup in Section \ref{sec:inst-gen}. We then compare our \mikele{static and dynamic model-strengthening strategies} with standard MILP solutions obtained through CPLEX in Section \ref{sec:experimental-exact}. Finally, we present results on the performance of the diverse developed metaheuristics in Section \ref{sec:experimental-heuristics}.
\blue{All experiments have been run on the same local machine powered by Apple M1 CPU} \textcolor{black}{(8 cores: 4 performance and 4 efficiency)}\blue{, using CPLEX 22.1.1 as a solver.}

\subsection{Instance Generation and Experimental Setup}\label{sec:inst-gen}

To study \prob and evaluate the performance of the proposed solution approaches, we generate test instances by adapting and extending well-known benchmark instances from the CVRPLIB dataset. This dataset provides a standardized set of CVRP instances, which we modify to accommodate the specific features that \prob introduces.\\

\vspace{-0.2cm}
\noindent \underline{\textbf{Initial Data Source:}} Our instance generation begins with the .vrp files available from the CVRPLIB \blue{\citep{uchoaInstances}}. These instances consist of a set of customer locations within a 100x100 unit square area and a single depot, which serves as the origin for all delivery vehicles. Specifically, we use the \blue{\cite{augerat1995}} instance set (denoted as set A), which provides standardized instances that serve as a foundation for our modifications.\\

\vspace{-0.2cm}
\noindent \underline{\textbf{Extended Instance Features:}}
To adapt these instances for \prob, we retain the original customer and depot locations but introduce several additional elements to reflect a more complex and realistic delivery environment:

\begin{itemize}
    \item \textbf{Delivery Points:} We generate positions for potential delivery points where clusters of customers can be served collectively.
    \item \textbf{Store locations and product inventory:} A fixed number of stores is generated, each offering a selection of products available for customer pick-up.
    \item \textbf{Customer demand and product requests:} Each customer has a unique demand, represented by a subset of products they require from nearby stores.
    \item \textbf{Time Windows for deliveries:} Each customer has specific time windows during which they can receive deliveries.
    \item \textbf{Vehicle fleet:} We define the number of vehicles available for making deliveries from the depot\rev{, together with the number of compartments $Q$ per vehicle}.
\end{itemize}
\underline{\textbf{Detailed steps in instance generation:}}
To construct instances aligned with the above specifications, we follow these steps:
\begin{enumerate}
    \item \textbf{Reading locations:} Customer and depot coordinates are read directly from the provided .vrp files. \rev{Travel times $t_{ij}$ are computed as the Euclidean distances between node coordinates, and we set $\lambda = 1$, so that $c_{ij} = t_{ij}$ (see Table~\ref{tab:parameters}).}
    \item \textbf{Customer clustering:} Customers are grouped into \( k \) clusters based on their spatial distribution using the K-Means clustering algorithm. Each cluster represents a potential service area for delivery points.
    \item \textbf{Delivery Point placement:} A specified number \( |D| \) of delivery points are generated. Each cluster is assigned at least one delivery point, while remaining points are randomly positioned within the 100x100 area.
    \item \textbf{Store generation:} We generate \( |S| \) store locations, dispersed across the 100x100 area, each with a distinct inventory of products.
    \item \textbf{Product assignment to stores:} A \blue{predefined number of} products is generated, with each store assigned a random subset of these products, representing the variety of items available at each location.
    \item \textbf{Customer orders:} Each customer is assigned an order consisting of a subset of the available products, representing their specific demand. \rev{For a semantically valid instance, every requested product must be stocked by at least one store; instances violating this condition are rejected during preprocessing for exact-model runs.}
\end{enumerate}
\underline{\textbf{Additional constraints and assignments:}}
\begin{itemize}
    \item \textbf{Delivery accessibility:} Each customer is assigned up to three delivery points, selected according to the characteristics of the instance set, from which the order can be received.
    \item \textbf{Time Windows for deliveries:} Delivery time windows are defined in three blocks, each lasting 4 hours: the first window is from 0 to 240 minutes, the second from 240 to 480 minutes, and the third from 480 to 720 minutes. For each customer, a time window is selected randomly for each preferred delivery point, simulating realistic delivery scheduling constraints.
\end{itemize}

This setup enables us to simulate a variety of logistical scenarios that incorporate clustered deliveries, multi-product demands, and time-constrained service requirements, thereby providing a \blue{solid} testing environment for evaluating the performance of \rev{the proposed solution methods} in realistic conditions.

\rev{Table~\ref{tab:parameters} reports the parameter values used in all experiments. The adaptive-layer and acceptance parameters follow common settings from the ALNS literature \citep{surveyalns} and were confirmed through preliminary tuning runs on a small subset of instances; in particular, the initial SA temperature and the initial RRT threshold are set relative to the objective value $f(s^0)$ of the initial solution of each run, which makes the acceptance behavior scale-independent across instance sizes. The DRL policy was trained on a separate set of instances generated with the same procedure as the benchmark of this section but with independent random draws; the training instances are disjoint from the evaluation benchmark, so all reported DRLH and DRL-pALNS results refer to instances unseen during training.}

\begin{table}[h!]
\centering
\caption{\rev{Parameter settings used in the computational experiments.}}
\label{tab:parameters}
\footnotesize
\begin{tabularx}{\textwidth}{@{}>{\raggedright\arraybackslash}p{0.19\textwidth}>{\raggedright\arraybackslash}p{0.31\textwidth}>{\raggedright\arraybackslash}X@{}}
\toprule
\textbf{Component} & \textbf{Parameter} & \textbf{Value} \\
\midrule
Objective & arc cost $c_{ij}$ / vehicle fixed cost \mikele{$\kappa$} & $c_{ij} = t_{ij}$ / \textcolor{black}{$\kappa = 1000$} \\
ALNS (destroy) & removal fraction (operators D1--D5) & uniform in $[0,0.1]$, $[0.1,0.3]$, $[0.3,0.5]$, $[0.5,0.7]$, $[0.7,0.9]$ \\
ALNS (scores) & $\sigma$ (new best / improving / accepted / rejected) & $3$ / $2$ / $1$ / $0.8$ \\
ALNS (RW) & reaction factor $\rho$ & $0.1$ \\
ALNS (SA) & $T^{(0)}$ / cooling rate $\epsilon$ / $T^{(final)}$ & $0.05 \cdot f(s^0)$ / $0.005$ / $10^{-2}$ \\
ALNS (RRT) & $T_{\text{start}}$ / $T_{\text{end}}$ / linear step $\delta_{\text{RRT}}$ & $0.05 \cdot f(s^0)$ / $0$ / $(T_{\text{start}} - T_{\text{end}})/1000$ (floored at $T_{\text{end}}$) \\
ALNS (MAB) & $\epsilon_{\text{MAB}}$-greedy exploration parameter $\epsilon_{\text{MAB}}$ & $0.1$ \\
ALNS ($\alpha$-UCB) & exploration weight $\alpha$ / initial avg.\ reward & $0.1$ / $1$ \\
pALNS & workers / refinement strategy \textcolor{black}{/ time split} & $6 = \{$RW, MAB, $\alpha$-UCB$\} \times \{$SA, RRT$\}$ / RW--SA \textcolor{black}{/ $87.5\%$ / $12.5\%$} \\
DRL-pALNS & time split $t_{DRLH}$ / $T_{pALNS}$ / $t_{refine}$ & \textcolor{black}{$12.5\%$ / $75\%$ / $12.5\%$ } \\
PPO & learning rate $\eta$ / clip $\epsilon_{\text{clip}}$ / discount $\gamma$ / GAE $\lambda_{\text{GAE}}$ & $3 \cdot 10^{-4}$ / $0.2$ / $0.99$ / $0.95$ \\
PPO & batch $B$ / epochs $K$ / $N_{episodes}$ / $T_{steps}$ & $64$ / $10$ / $1000$ / $200$ \\
Policy network & architecture & MLP, 1 hidden layer, 256 neurons, softmax \\
\bottomrule
\end{tabularx}
\end{table}


We generated a diverse set of problem instances for \prob. These instances are grouped into \textcolor{black}{five categories (\textbf{a}, \textbf{b}, \textbf{c}, \textbf{d}, \textbf{e})} based on the total number of nodes in the network. Each category is further divided into five subgroups, \rev{with 10 instances per subgroup.} Each subgroup introduces a progressive increase in problem size and complexity by varying key parameters such as the number of customers, stores, delivery points, and product types.

\blue{Table \ref{tab:instances} provides a summary of the instance characteristics.} Across all categories, the time windows, alternative delivery options, and other operational constraints remain consistent to ensure comparability. \textcolor{black}{In particular, Category~\textbf{e} extends the benchmark to extra-large networks (88 nodes, 45--95 customers, 30 stores, 58 delivery points, and 15 products across subgroups e1--e5) to assess scalability on realistic urban-scale instances.}

\begin{table}[h!]
    \centering
    \caption{Overview of the generated instances.}
    \label{tab:instances}
    \scriptsize
    \setlength{\tabcolsep}{4pt} 
    \begin{tabular}{lccccc}
    \toprule
    \textbf{Instance} & \textbf{Nb. of} & \textbf{Nb. of} & \textbf{Nb. of} & \textbf{Nb. of} & \textbf{Nb. of} \\
     \textbf{ID} & \textbf{Nodes} & \textbf{Customers} & \textbf{Stores} & \textbf{Delivery} & \textbf{Products} \\
        \textbf{} & \textbf{} & (subgroups) & \textbf{} & \textbf{Points} & \textbf{} \\
    \midrule
    \textbf{Category a} & \multicolumn{5}{l}{} \\
    a1--a5 & 8 & \{4, 10, 14, 17, 22\} & 3 & 5 & 3 \\
    \textbf{Category b} & \multicolumn{5}{l}{} \\
    b1--b5 & 15 & \{4, 10, 14, 17, 22\} & 5 & 10 & 5 \\
    \textbf{Category c} & \multicolumn{5}{l}{} \\
    c1--c5 & 30 & \{14, 17, 22, 30, 36\} & 10 & 20 & 7 \\
    \textbf{Category d} & \multicolumn{5}{l}{} \\
    d1--d5 & 45 & \{22, 30, 36, 45, 55\} & 15 & 30 & 10 \\
    \textcolor{black}{\textbf{Category e}} & \multicolumn{5}{l}{} \\
    \textcolor{black}{e1--e5} & \textcolor{black}{88} & \textcolor{black}{\{45, 55, 70, 85, 95\}} & \textcolor{black}{30} & \textcolor{black}{58} & \textcolor{black}{15} \\
    \bottomrule
    \end{tabular}
\end{table}

\subsection{Standard vs Statically Strengthened MILP vs Branch-and-Cut} \label{sec:experimental-exact}

\begin{table}[h!]
\centering
\caption{\mikele{Exact approaches: comparison of the results obtained for the standard MILP, the statically strengthened MILP (viMILP), and the dynamically strengthened Branch-and-Cut framework (BnC).} }
\label{tab:comparison}
\footnotesize
\setlength{\tabcolsep}{4pt} 
\begin{tabular}{ll cccc cccc cccc}
\toprule
\textbf{Cat.} & \textbf{Sub.} & \multicolumn{4}{c}{\textbf{MILP}} & \multicolumn{4}{c}{\textbf{viMILP}} & \multicolumn{4}{c}{\textbf{BnC}} \\
\cmidrule(lr){3-6} \cmidrule(lr){7-10} \cmidrule(lr){11-14}
& & \textbf{Opt.} & \textbf{Feas.} & \textbf{Gap} & \textbf{Time[s]}
& \textbf{Opt.} & \textbf{Feas.} & \textbf{Gap} & \textbf{Time[s]}
& \textbf{Opt.} & \textbf{Feas.} & \textbf{Gap} & \textbf{Time[s]} \\
\midrule
\multirow{6}{*}{\textbf{a}} & a1 & 10 & 10 & 0 & 0.4 & 10 & 10 & 0 & 0.2 & 10 & 10 & 0 & 0.6 \\
& a2 & 10 & 10 & 0 & 36.2 & 10 & 10 & 0 & 4.1 & 10 & 10 & 0 & 7.2 \\
& a3 & 10 & 10 & 0 & 112 & 10 & 10 & 0 & 49.3 & 10 & 10 & 0 & 68.5 \\
& a4 & 10 & 10 & 0 & 39.2 & 10 & 10 & 0 & 9.9 & 10 & 10 & 0 & 45.3 \\
& a5 & 9 & 10 & 0.004 & 961 & 10 & 10 & 0 & 563 & 9 & 10 & 0.046 & 1254 \\
\cmidrule(lr){2-14}
& \textbf{Total/Avg} & 49 & 50 & 0.001 & \textcolor{black}{230} & 50 & 50 & 0 & \textcolor{black}{125} & 49 & 50 & 0.009 & \textcolor{black}{275} \\
\midrule
\multirow{6}{*}{\textbf{b}} & b1 & 10 & 10 & 0 & 18.8 & 10 & 10 & 0 & 1.3 & 10 & 10 & 0 & 15.8 \\
& b2 & 9 & 10 & 0.006 & 889 & 10 & 10 & 0 & 214 & 4 & 10 & 0.041 & 2330 \\
& b3 & 4 & 10 & 0.160 & 3151 & 9 & 10 & 0.046 & 1140 & 0 & 9 & 0.105 & 3600+ \\
& b4 & 2 & 8 & 0.304 & 3104 & 2 & 7 & 0.203 & 3224 & 0 & 7 & 0.591 & 3600+ \\
& b5 & 0 & 6 & 0.305 & 3600+ & 0 & 0 & - & 3600+ & 0 & 0 & - & 3600+ \\
\cmidrule(lr){2-14}
& \textbf{Total/Avg} & 25 & 44 & 0.134 & 2152 & 31 & 37 & 0.051 & 1636 & 14 & 36 & 0.153 & 2629 \\
\midrule
\multirow{6}{*}{\textbf{c}} & c1 & 0 & 2 & 0.851 & 3600+ & 0 & 2 & 0.656 & 3600+ & 0 & 3 & 0.856 & 3600+ \\
& c2 & 0 & 2 & 0.842 & 3600+ & 0 & 2 & 0.910 & 3600+ & 0 & 3 & 0.932 & 3600+ \\
& c3 & 0 & 1 & 0.910 & 3600+ & 0 & 2 & 0.947 & 3600+ & 0 & 0 & - & 3600+ \\
& c4 & 0 & 0 & - & 3600+ & 0 & 0 & - & 3600+ & 0 & 0 & - & 3600+ \\
& c5 & 0 & 0 & - & 3600+ & 0 & 0 & - & 3600+ & 0 & 0 & - & 3600+ \\
\cmidrule(lr){2-14}
& \textbf{Total/Avg} & 0 & 5 & 0.859 & 3600+ & 0 & 6 & 0.838 & 3600+ & 0 & 6 & 0.894 & 3600+ \\
\midrule
\multirow{6}{*}{\textbf{d}} & d1 & 0 & 0 & - & 3600+ & 0 & 0 & - & 3600+ & 0 & 0 & - & 3600+ \\
& d2 & 0 & 0 & - & 3600+ & 0 & 0 & - & 3600+ & 0 & 0 & - & 3600+ \\
& d3 & 0 & 0 & - & 3600+ & 0 & 0 & - & 3600+ & 0 & 0 & - & 3600+ \\
& d4 & 0 & 0 & - & 3600+ & 0 & 0 & - & 3600+ & 0 & 0 & - & 3600+ \\
& d5 & 0 & 0 & - & 3600+ & 0 & 0 & - & 3600+ & 0 & 0 & - & 3600+ \\
\cmidrule(lr){2-14}
& \textbf{Total/Avg} & 0 & 0 & - & 3600+ & 0 & 0 & - & 3600+ & 0 & 0 & - & 3600+ \\
\midrule
\multirow{6}{*}{\textcolor{black}{\textbf{e}}} & \textcolor{black}{e1} & \textcolor{black}{0} & \textcolor{black}{0} & \textcolor{black}{-} & \textcolor{black}{3600+} & \textcolor{black}{0} & \textcolor{black}{0} & \textcolor{black}{-} & \textcolor{black}{3600+} & \textcolor{black}{0} & \textcolor{black}{0} & \textcolor{black}{-} & \textcolor{black}{3600+} \\
& \textcolor{black}{e2} & \textcolor{black}{0} & \textcolor{black}{0} & \textcolor{black}{-} & \textcolor{black}{3600+} & \textcolor{black}{0} & \textcolor{black}{0} & \textcolor{black}{-} & \textcolor{black}{3600+} & \textcolor{black}{0} & \textcolor{black}{0} & \textcolor{black}{-} & \textcolor{black}{3600+} \\
& \textcolor{black}{e3} & \textcolor{black}{0} & \textcolor{black}{0} & \textcolor{black}{-} & \textcolor{black}{3600+} & \textcolor{black}{0} & \textcolor{black}{0} & \textcolor{black}{-} & \textcolor{black}{3600+} & \textcolor{black}{0} & \textcolor{black}{0} & \textcolor{black}{-} & \textcolor{black}{3600+} \\
& \textcolor{black}{e4} & \textcolor{black}{0} & \textcolor{black}{0} & \textcolor{black}{-} & \textcolor{black}{3600+} & \textcolor{black}{0} & \textcolor{black}{0} & \textcolor{black}{-} & \textcolor{black}{3600+} & \textcolor{black}{0} & \textcolor{black}{0} & \textcolor{black}{-} & \textcolor{black}{3600+} \\
& \textcolor{black}{e5} & \textcolor{black}{0} & \textcolor{black}{0} & \textcolor{black}{-} & \textcolor{black}{3600+} & \textcolor{black}{0} & \textcolor{black}{0} & \textcolor{black}{-} & \textcolor{black}{3600+} & \textcolor{black}{0} & \textcolor{black}{0} & \textcolor{black}{-} & \textcolor{black}{3600+} \\
\cmidrule(lr){2-14}
& \textcolor{black}{\textbf{Total/Avg}} & \textcolor{black}{0} & \textcolor{black}{0} & \textcolor{black}{-} & \textcolor{black}{3600+} & \textcolor{black}{0} & \textcolor{black}{0} & \textcolor{black}{-} & \textcolor{black}{3600+} & \textcolor{black}{0} & \textcolor{black}{0} & \textcolor{black}{-} & \textcolor{black}{3600+} \\
\bottomrule
\end{tabular}
\end{table}

\blue{To assess the performance of the different exact approaches developed, we compare three strategies in Table~\ref{tab:comparison}: the standard MILP formulation solved by CPLEX \blue{(see Section \ref{sec:probdef})}, \mikele{the statically strengthened MILP (retaining the label \textbf{viMILP} used in the experiments; see Section \ref{sec:vi}), and the BnC methodology, where the two high-cardinality strengthening families are generated dynamically during branch-and-bound (see Section \ref{sec:bnc})}.} \rev{Only semantically valid instances are meaningful for these exact formulations; in particular, every requested product must be available at at least one store.} The results displayed in Table \ref{tab:comparison}, separated by instance categories of increasing complexity and by subgroups (categories \textbf{a} to \textcolor{black}{\textbf{e}}, subgroups 1 to 5), reveal trade-offs between solution quality, computational efficiency, and scalability. \blue{More precisely, the \textbf{Opt.} column shows the number of instances that were solved to optimality by that specific method; the \textbf{Feas.} column similarly indicates the number of instances for which a feasible solution was found; the \textbf{Gap} column gives the average \rev{relative optimality} gap \rev{over the instances with a feasible incumbent (instances solved to optimality contribute a gap of zero)}; \textbf{Time[s]} represents the average running time over the instances in that subgroup\rev{, where runs hitting the time limit (marked ``3600+'') are counted at 3600~s, so the corresponding averages are lower bounds}.} \rev{For category summary rows, \textbf{Opt.} and \textbf{Feas.} report totals over the category, \textbf{Gap} reports the average over all instances of the category with a feasible incumbent, and \textbf{Time[s]} reports the average over all instances of the category. The rows for categories \textbf{d} \textcolor{black}{and \textbf{e}} report the outcome of the comparable exact campaign: no reportable feasible exact solution was retained within the one-hour limit.}

\paragraph{Category a: Small-scale instances.}
For small-scale instances (8 nodes, up to 22 customers), all three methods achieve optimal solutions for almost all instance subgroups. \rev{Across category \textbf{a}, viMILP solves \textcolor{black}{all 50} instances to optimality and finds a feasible solution for all of them; the standard MILP and BnC each solve 49 instances to optimality.} However, significant differences emerge in computational efficiency. \rev{The viMILP approach is the fastest exact variant on average, reducing the average running time from \textcolor{black}{230~s} for the standard MILP to \textcolor{black}{125~s}.} BnC exhibits higher computational overhead on several subgroups, likely due to callback-management overhead and the limited benefit of adding selected cuts dynamically on already manageable instances. \textcolor{black}{The hardest subgroup in this category is a5: all methods find feasible solutions, and viMILP still solves all 10 instances to optimality, whereas the standard MILP and BnC each solve 9 within the time limit.} This indicates that, for the reported small instances, the strongest exact approach is the statically strengthened model rather than the dynamic BnC variant.

\paragraph{Category b: Medium-scale instances.}
For medium-scale instances (15 nodes, up to 22 customers), the benefits of \mikele{the strengthening constraints and reductions} persist but diminish as problem complexity grows. \rev{viMILP solves all instances in subgroups b1 and b2 to optimality and remains the strongest exact approach over the whole category, with 31 optimal solutions and 37 feasible incumbents. The standard MILP finds more feasible incumbents overall (44/50) but proves optimality less often (25/50), while BnC proves optimality for 14 instances and finds feasible incumbents for 36.} By contrast, BnC requires more time on the harder subgroups, which indicates that in the current implementation the extra callback overhead is not compensated by sufficiently strong dynamic cuts on these mid-sized instances. \rev{On b5, no method proves optimality; only the standard MILP returns feasible incumbents, and these remain with substantial optimality gaps.} These results illustrate the intrinsic difficulty of both reaching and proving high-quality solutions as the number of stores, delivery points, and customer requests increases.

\paragraph{Categories c, d, \textcolor{black}{and e}: Large-scale instances.}
For large-scale instances (30--\textcolor{black}{88} nodes, up to \textcolor{black}{95} customers), all strategies fail to prove optimality within the 3600~s time limit. \rev{In category \textbf{c}, the exact methods find only a small number of feasible incumbents: 5 for the standard MILP, 6 for viMILP, and 6 for BnC over 50 instances. No feasible incumbent is found in subgroups c4 and c5 by any exact method.} This suggests that \mikele{static model strengthening} helps navigate the solution space in some cases, although it remains insufficient for consistently obtaining feasible, let alone optimal, solutions. \rev{Categories \textbf{d} \textcolor{black}{and \textbf{e}} are larger than c5 in both network size and number of customers; since c4 and c5 already produce no feasible exact incumbents, categories \textbf{d} \textcolor{black}{and \textbf{e}} are treated as unsolved by the exact methods in the reported comparison.} This highlights the need to explore alternative exact strategies, instance decomposition, or metaheuristics to manage the exponential increase in combinatorial complexity associated with these problems.

\paragraph{General insights.}
The experiments demonstrate that \mikele{the statically added strengthening constraints and reductions} substantially improve solving efficiency for small-to-medium instances by strengthening LP relaxations and reducing branching effort. In the reported experiments, this makes viMILP the strongest exact variant overall. However, its utility diminishes \textcolor{black}{as instance size grows; on b5, for instance, viMILP finds no incumbent whereas the standard MILP finds six}. While BnC theoretically offers adaptability, its dynamic overhead 
\blue{reduces} potential gains in most cases. \rev{The results therefore support a cautious interpretation: BnC is a useful exact-design experiment, but the evidence favors the statically strengthened MILP for this formulation and benchmark set.} For the largest instances, however, neither \mikele{the static nor the dynamic strengthening strategy} proves sufficient, revealing a core limitation of these exact approaches under the current formulation and implementation. \rev{We also note that all exact results were obtained with a single solver (CPLEX 22.1.1); other state-of-the-art solvers, such as Gurobi, may exhibit different relative behavior across the three exact variants, and extending the comparison to additional solvers is a natural direction for further benchmarking. Another natural extension of the exact-method comparison is warm-starting the solver with a heuristically constructed feasible solution, which could improve incumbent availability on the medium and large instances.}

\subsection{Comparative Analysis of sALNS, pALNS, DRLH, and DRL-pALNS Performance} \label{sec:experimental-heuristics}
{\color{black}
In this section, we compare sALNS (Section~\ref{sec:alns}), pALNS (Section~\ref{sec:palns}), DRLH (Section~\ref{sec:drlh}), and DRL-pALNS (Section~\ref{sec:drl-palsn}) on all five instance categories (\textbf{a}--\textbf{e}). Each method receives the same aggregate CPU-time budget of $120$\,s per run across its active processes. We also report wall-clock time to measure the speedup from parallel execution.

\paragraph{Equal-CPU-time experimental setting.}
The parallel methods, pALNS and DRL-pALNS, use six worker processes during parallel exploration. A fixed wall-clock budget would therefore give them more total CPU time than the sequential methods, sALNS and DRLH. We instead set each method's stopping budget to a common aggregate CPU budget of $C = 120$\,s per run, accounting for its process multiplier:
\begin{itemize}
    \item \textbf{sALNS and DRLH (single process):} Both methods run sequentially on one core and stop after $120$\,s of process CPU time.
    \item \textbf{pALNS (6 workers + sequential refinement):} We allocate $87.5\%$ of the wall-clock budget to six concurrent workers and $12.5\%$ to single-process refinement. The effective CPU multiplier is $6 \times 0.875 + 1 \times 0.125 = 5.375$. This gives a nominal wall-clock budget of $120 / 5.375 \approx 22.33$\,s, comprising $19.53$\,s of parallel search and $2.79$\,s of refinement.
    \item \textbf{DRL-pALNS (sequential DRLH + 6 workers + sequential refinement):} We allocate $12.5\%$ of the wall-clock budget to sequential DRLH initialization, $75\%$ to six concurrent pALNS workers, and $12.5\%$ to sequential refinement. The effective CPU multiplier is $1 \times 0.125 + 6 \times 0.75 + 1 \times 0.125 = 4.75$. This gives a nominal wall-clock budget of $120 / 4.75 \approx 25.26$\,s, comprising $3.16$\,s for DRLH, $18.95$\,s for parallel search, and $3.16$\,s for refinement.
\end{itemize}
We evaluated all four methods on 250 instances in Categories~\textbf{a}--\textbf{e}, \textcolor{black}{executing 5 independent runs per instance (1250 feasible runs per method, 5000 runs in total)}. Every reported solution serves all customers without unserved requests. On Categories~\textbf{a}--\textbf{d} (200 instances), measured aggregate CPU times are close to the $120$\,s target for all methods ($120.2$--$120.4$\,s). Category~\textbf{e} contains 50 extra-large instances with 45--95 customers. Destroy--repair iterations take several seconds on these instances, so finishing an iteration at a phase boundary can push CPU time above the nominal cap. \textcolor{black}{In the discussion below, we therefore also report aggregate metrics over the \textbf{a}--\textbf{d} block separately from the overall \textbf{a}--\textbf{e} summary.}

Table~\ref{tab:combined_results} reports results by subgroup, following the layout of Table~\ref{tab:comparison}. For each subgroup and method, \textbf{Obj.} is the mean objective across instances, after averaging the available runs for each instance. \textbf{Wins} counts instances for which a method has the uniquely best result. 

\begin{table}[htbp]
\centering
\begin{threeparttable}
\caption{\textcolor{black}{Equal-CPU (120\,s) final objectives and outright wins by instance subgroup across Categories~\textbf{a}--\textbf{e}.}}
\label{tab:combined_results}
\footnotesize
\renewcommand{\arraystretch}{0.94}
\setlength{\tabcolsep}{4.8pt}
\begin{tabular}{@{}ll*{4}{rr}@{}}
\toprule
 & & \multicolumn{2}{c}{\textbf{sALNS}} & \multicolumn{2}{c}{\textbf{pALNS}} &
     \multicolumn{2}{c}{\textbf{DRLH}} & \multicolumn{2}{c}{\textbf{DRL-pALNS}} \\
\cmidrule(lr){3-4}\cmidrule(lr){5-6}\cmidrule(lr){7-8}\cmidrule(l){9-10}
\textbf{Category} & \textbf{Subgroup} &
\textbf{Obj.} & \textbf{Wins} & \textbf{Obj.} & \textbf{Wins} &
\textbf{Obj.} & \textbf{Wins} & \textbf{Obj.} & \textbf{Wins} \\
\midrule
\multirow{5}{*}{\textbf{a}} & a1 & \textbf{1217.70} & 0 & \textbf{1217.70} & 0 & \textbf{1217.70} & 0 & \textbf{1217.70} & 0 \\
 & a2 & \textbf{1471.35} & 0 & \textbf{1471.35} & 0 & \textbf{1471.35} & 0 & \textbf{1471.35} & 0 \\
 & a3 & 1521.07 & 0 & \textbf{1519.96} & 2 & 1523.17 & 0 & 1523.01 & 0 \\
 & a4 & 2234.25 & 0 & \textbf{2231.21} & 1 & 2233.76 & 0 & 2231.70 & 0 \\
 & a5 & 2621.05 & 0 & 2618.03 & 2 & \textbf{2589.30} & 1 & 2618.76 & 0 \\
\midrule
 & \textbf{Avg} & 1813.09 & 0.0 & 1811.65 & 1.0 & \textbf{1807.06} & 0.2 & 1812.50 & 0.0 \\
\midrule
\multirow{5}{*}{\textbf{b}} & b1 & \textbf{1232.55} & 0 & \textbf{1232.55} & 0 & \textbf{1232.55} & 0 & \textbf{1232.55} & 0 \\
 & b2 & \textbf{1311.95} & 0 & \textbf{1311.95} & 0 & \textbf{1311.95} & 0 & \textbf{1311.95} & 0 \\
 & b3 & 1815.45 & 1 & \textbf{1810.94} & 0 & 1814.30 & 0 & 1815.09 & 0 \\
 & b4 & 1955.74 & 1 & \textbf{1949.67} & 1 & 1954.27 & 0 & 1954.10 & 1 \\
 & b5 & \textbf{2466.16} & 1 & 2472.11 & 0 & 2473.54 & 0 & 2468.10 & 0 \\
\midrule
 & \textbf{Avg} & 1756.37 & 0.6 & \textbf{1755.45} & 0.2 & 1757.32 & 0.0 & 1756.36 & 0.2 \\
\midrule
\multirow{5}{*}{\textbf{c}} & c1 & 1353.48 & 0 & \textbf{1353.32} & 1 & 1355.30 & 0 & 1353.74 & 2 \\
 & c2 & 1453.24 & 1 & \textbf{1448.15} & 2 & 1460.55 & 0 & 1450.80 & 1 \\
 & c3 & 2077.44 & 0 & 2036.02 & 5 & 2082.32 & 1 & \textbf{2006.72} & 2 \\
 & c4 & 2608.31 & 2 & 2612.78 & 1 & 2613.43 & 0 & \textbf{2600.59} & 5 \\
 & c5 & 2632.99 & 3 & 2641.40 & 2 & 2754.81 & 1 & \textbf{2616.35} & 4 \\
\midrule
 & \textbf{Avg} & 2025.09 & 1.2 & 2018.33 & 2.2 & 2053.28 & 0.4 & \textbf{2005.64} & 2.8 \\
\midrule
\multirow{5}{*}{\textbf{d}} & d1 & 1754.52 & 6 & \textbf{1721.21} & 1 & 1958.43 & 0 & 1730.03 & 3 \\
 & d2 & 2559.90 & 3 & 2576.20 & 0 & 2540.02 & 2 & \textbf{2482.41} & 5 \\
 & d3 & 2620.59 & 5 & 2645.96 & 1 & 2714.03 & 0 & \textbf{2618.12} & 4 \\
 & d4 & 3083.31 & 3 & 2926.02 & 2 & 3361.76 & 0 & \textbf{2899.47} & 5 \\
 & d5 & 3840.91 & 2 & 3919.34 & 0 & 4192.95 & 1 & \textbf{3660.43} & 7 \\
\midrule
 & \textbf{Avg} & 2771.85 & 3.8 & 2757.75 & 0.8 & 2953.44 & 0.6 & \textbf{2678.09} & 4.8 \\
\midrule
\multirow{5}{*}{\textbf{e}} & e1 & 2896.78 & 4 & 2983.84 & 0 & 3136.74 & 1 & \textbf{2841.43} & 5 \\
 & e2 & 3760.71 & 2 & 3740.28 & 1 & 3759.42 & 1 & \textbf{3450.40} & 6 \\
 & e3 & 4613.79 & 2 & 4678.75 & 2 & 4855.06 & 0 & \textbf{4542.94} & 6 \\
 & e4 & 5654.95 & 3 & 5665.08 & 2 & 5605.80 & 1 & \textbf{5251.74} & 4 \\
 & e5 & 5372.57 & 3 & 5401.43 & 3 & 5468.42 & 1 & \textbf{5294.71} & 3 \\
\midrule
 & \textbf{Avg} & 4459.76 & 2.8 & 4493.87 & 1.6 & 4565.09 & 0.8 & \textbf{4276.24} & 4.8 \\
\bottomrule
\end{tabular}
\begin{tablenotes}[flushleft]
\footnotesize
\item \textit{Obj.} is the mean final objective across instances after averaging the available runs for each instance and method; bold marks the lowest mean in each row. \textit{Wins} counts instances with a uniquely lowest mean (of the 250 instances). \textit{Avg} gives equal weight to the five subgroups within each category. 
\end{tablenotes}
\end{threeparttable}
\end{table}

\paragraph{Solution quality analysis.}
Under the equal-CPU budget, relative performance depends on instance size. On Categories~\textbf{a} and \textbf{b}, the \textcolor{black}{category} mean objectives differ by at most $0.33\%$. Of these 100 instances, 89 tie for the best result. At these scales, parallelization mainly reduces wall-clock time. pALNS and DRL-pALNS average $25.5$\,s and $28.5$\,s, compared with $120.0$\,s for sALNS. These runtimes correspond to speedups of $4.7\times$ for pALNS and $4.2\times$ for DRL-pALNS.

From Category~\textbf{c} onward, DRL-pALNS achieves the lowest category mean. It records the lowest mean objective in 12 of the 15 subgroups across Categories~\textbf{c}--\textbf{e}, including every subgroup from d2 to e5. Relative to sALNS, DRL-pALNS reduces the mean objective by $0.96\%$ on \textbf{c} ($2005.64$ versus $2025.09$), $3.38\%$ on \textbf{d} ($2678.09$ versus $2771.85$), and $4.11\%$ on \textbf{e} ($4276.24$ versus $4459.76$). It also wins the most instances in each of these categories: 14 in \textbf{c}, 24 in \textbf{d}, and 24 in \textbf{e}, compared with 6, 19, and 14 wins for sALNS.

Across all 250 instances, DRL-pALNS has the lowest overall average objective ($2505.77$, compared with $2565.23$ for sALNS, a $2.32\%$ reduction). It records 63 outright wins and ties for first on \textcolor{black}{96} other instances, for a best-or-tied result on \textcolor{black}{159} of 250 instances. Its average wall-clock time is $37.7$\,s, compared with $124.1$\,s for sALNS, a $3.30\times$ speedup. pALNS takes $33.9$\,s, a $3.66\times$ speedup. On the 200 instances in the \textbf{a}--\textbf{d} block, DRL-pALNS has a $1.36\%$ lower mean objective than sALNS ($2063.15$ versus $2091.60$) and 39 outright wins. Its average wall-clock time is $29.3$\,s, compared with $120.3$\,s for sALNS, a $4.11\times$ speedup. Standalone DRLH has the highest mean objective on Categories~\textbf{c}--\textbf{e}: $2.42\%$ above sALNS overall and $6.55\%$ higher on \textbf{d}. It records 10 outright wins across all categories. These results indicate that the learned policy performs better as an initialization stage within parallel ALNS than as a standalone solver.

\begin{figure}[htbp]
    \centering
    \includegraphics[width=\textwidth]{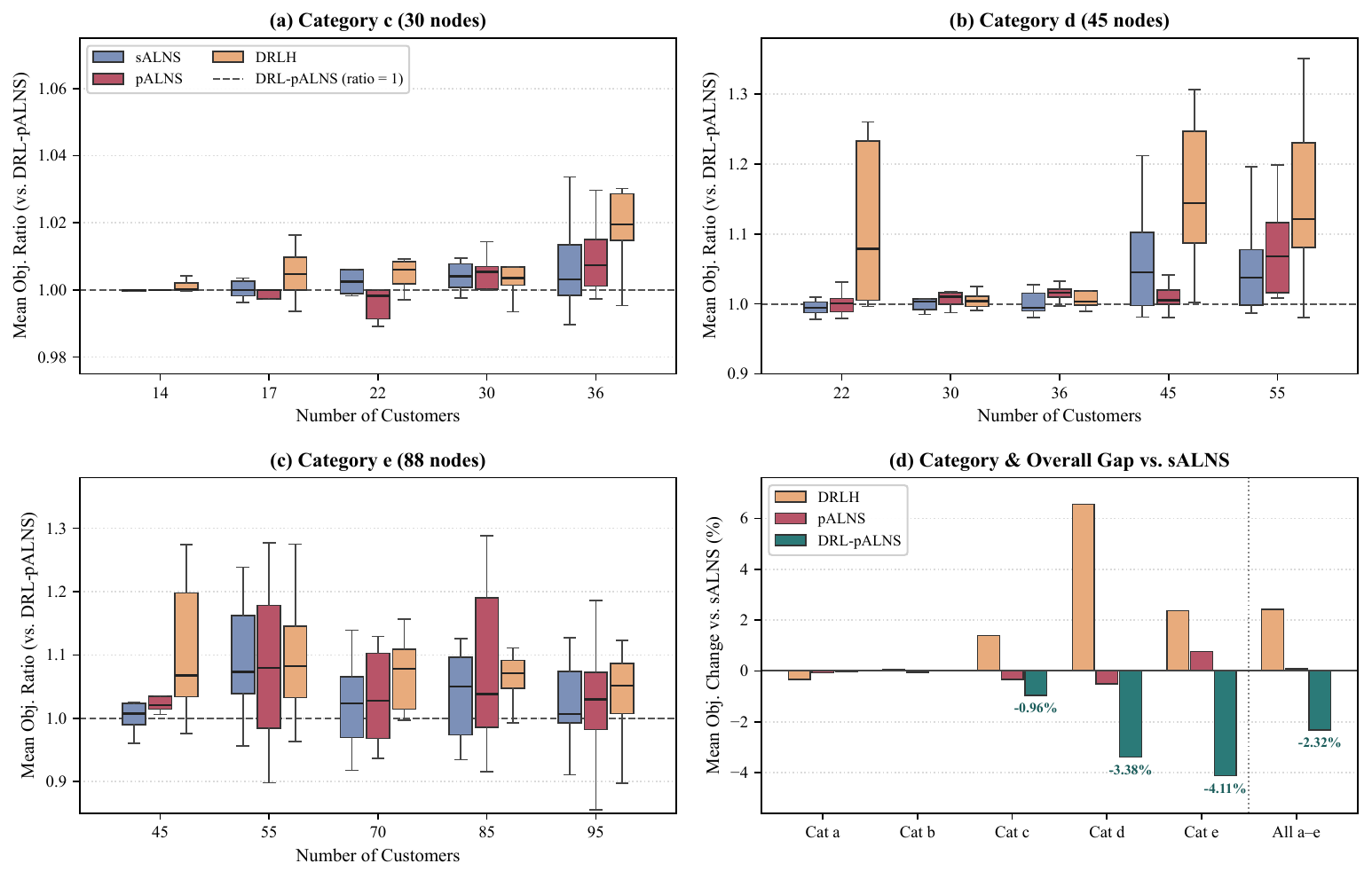}
    \caption{\textcolor{black}{Equal-CPU (120\,s) relative performance across instance scales. Panels~(a)--(c) show distributions of the per-instance mean objective ratio of sALNS, pALNS, and DRLH relative to DRL-pALNS (dashed line, ratio = 1; values above 1 indicate higher cost than DRL-pALNS) for Categories~\textbf{c}, \textbf{d}, and \textbf{e} grouped by number of customers. Panel~(d) displays the category-level and overall (\textbf{a}--\textbf{e}) percentage change in average objective relative to sALNS \textcolor{black}{computed from the subgroup results in} Table~\ref{tab:combined_results}.}}
    \label{fig:perf_ratio}
\end{figure}

Figure~\ref{fig:perf_ratio} shows the objective ratios relative to DRL-pALNS for Categories~\textbf{c}--\textbf{e}. \textcolor{black}{For the larger subgroups (from 30 customers onward in Categories~\textbf{c} and \textbf{d} and across all of Category~\textbf{e}), the medians and upper quartiles for sALNS, pALNS, and DRLH lie predominantly above the DRL-pALNS reference line.} Panel~(d) shows the category and overall percentage changes relative to sALNS \textcolor{black}{computed from} Table~\ref{tab:combined_results}. The figure indicates that DRL-pALNS's gains increase with instance size, while standalone DRLH has larger objective gaps.

\paragraph{Comparison against proven MILP optima.}
On the 81 instances in Categories~\textbf{a} and \textbf{b} with proven optimal solutions (50 in \textbf{a} and 31 in \textbf{b}; see Section~\ref{sec:experimental-exact}), the four methods have similar average optimality gaps. The gaps are $6.47\%$ for sALNS, $6.36\%$ for pALNS, $5.98\%$ for DRLH, and $6.42\%$ for DRL-pALNS. The optimum is matched by all methods in the complete set of instances belonging to subgroups \textbf{a1}, \textbf{a2}, \textbf{b1}, and \textbf{b2}. Most of the remaining gap comes from a small number of instances where the exact solver saves one vehicle which is the biggest impact in cost in our objective function. viMILP is therefore the preferred method for these small instances. The metaheuristics, especially DRL-pALNS, are more useful at medium and extra-large scales (Categories~\textbf{c}--\textbf{e}), where exact solvers fail to prove optimality or find feasible solutions.
}

\subsection{\textcolor{black}{Representative Large-Instance Analysis and Managerial Insights}}
{\color{black}
To complement the summarized results in Table~\ref{tab:combined_results}, in this \textcolor{black}{section we} examine a representative extra-large instance from subgroup \textbf{e5} (88 nodes, 95 customers, 30 stores, 58 delivery points, 15 products), and report its outcomes across \textcolor{black}{three representative independent runs} under the equal-CPU protocol of Section~\ref{sec:experimental-heuristics}.

\begin{table}[htbp]
\centering
\caption{\textcolor{black}{Comparison of sALNS, pALNS, DRLH, and DRL-pALNS on a representative extra-large instance from subgroup \textbf{e5} (95 customers, \textcolor{black}{3 representative runs} under the 120\,s equal-CPU protocol). Parentheses indicate the number of vehicles used.}}
\label{tab:instance_analysis}
\footnotesize
\begin{tabular}{lrrrr}
\toprule
 & \textbf{sALNS} & \textbf{pALNS} & \textbf{DRLH} & \textbf{DRL-pALNS} \\
\midrule
Run 1 & 4966.23 (3) & \textbf{4475.39} (3) & 4548.26 (3) & 4543.76 (3) \\
Run 2 & 5425.94 (4) & 5359.02 (4) & 4936.14 (3) & \textbf{4772.70} (3) \\
Run 3 & 4698.70 (3) & 5503.34 (4) & 5600.43 (4) & \textbf{4596.13} (3) \\
\midrule
\textbf{Average} & 5030.29 & 5112.58 & 5028.28 & \textbf{4637.53} \\
\textbf{Best run} & 4698.70 & \textbf{4475.39} & 4548.26 & 4543.76 \\
\textbf{Std.\ dev.} & 367.8 & 556.5 & 532.1 & \textbf{120.0} \\
\textbf{Mean wall time (s)} & 151.8 & 72.8 & 136.6 & \textbf{67.9} \\
\bottomrule
\end{tabular}
\end{table}

Table~\ref{tab:instance_analysis} reflects the aggregate behavior observed on Category~\textbf{e}. DRL-pALNS achieves the lowest average objective ($4637.53$), improving by $7.8\%$ over sALNS ($5030.29$), $9.3\%$ over pALNS ($5112.58$), and $7.8\%$ over DRLH ($5028.28$), while completing in less than half the wall-clock time of sALNS ($67.9$\,s vs.\ $151.8$\,s, a $2.24\times$ speedup). Equally notable is solution reliability: DRL-pALNS is the only method that consistently serves all 95 customers with three vehicles in every run, keeping its run-to-run standard deviation at $120.0$, more than three times lower than sALNS ($367.8$) and over four times lower than pALNS ($556.5$) and DRLH ($532.1$). While pALNS attains the single best run ($4475.39$), it slips to a four-vehicle plan in two of its three runs, raising its mean cost substantially.

From a managerial standpoint, this reliability directly impacts fleet sizing and daily operating costs. Because each additional vehicle carries a large fixed deployment cost alongside routing distance, consistently consolidating 95 multi-product customer orders into three routes rather than four provides substantial cost savings and more predictable operational plans.
}


\section{Conclusion}\label{sec:conclusion}

In this study, we introduced and investigated the Multi-Compartment Pickup and Delivery Problem with Time Windows and Alternative Destinations (\prob), motivated by the complexities of modern omnichannel and multi-retail delivery systems. This problem, characterized by capacitated vehicles, multi-product orders, and alternative delivery locations with time constraints, presents significant challenges for optimization. To address these, we first provided a mathematical formulation as a Mixed Integer Linear Program, strengthened it with \mikele{valid inequalities, optimality-preserving reductions, symmetry breaking, and preprocessing fixings}, and developed a practical Branch-and-Cut framework for exact solution attempts. Recognizing the computational limitations of exact methods for larger instances, we designed a \textcolor{black}{sequential} Adaptive Large Neighborhood Search \blue{(sALNS)} algorithm. Furthermore, we explored \textcolor{black}{parallelized diversified search}, leading to a parallelized ALNS (pALNS). \blue{Building on recent developments in Deep Reinforcement Learning, we also developed a DRL-based hyperheuristic (DRLH), in which a trained policy replaces the classical adaptive mechanism for selecting destroy and repair operators. To integrate DRL into our parallel framework, we then proposed the DRL-pALNS algorithm.} To properly evaluate the performance of these approaches, we constructed an extensive set of benchmark instances, expanding upon the established CVRPLIB dataset to reflect the novelties of the problem under study.

On the exact-method side, the experiments show that the statically strengthened MILP (viMILP) is the strongest exact variant in the reported setting, especially on small and medium instances. The callback-based BnC variant remains informative as a practical hybrid strengthening framework, but it does not provide a systematic advantage over viMILP in the current implementation, and exact methods in general remain severely limited on the larger instances.

{\color{black}
Our heuristic experiments, conducted under an equal-CPU-time budget of 120\,s per run across 250 instances (Categories~\textbf{a}--\textbf{e}, up to 95 customers), show the benefit of combining parallel ALNS with DRL-guided initialization. On the small instances in Categories~\textbf{a} and \textbf{b}, all four methods achieve nearly identical solution quality (within $0.33\%$), while pALNS and DRL-pALNS run $4.2$--$4.7\times$ faster in wall-clock time. As instance size increases across Categories~\textbf{c}, \textbf{d}, and \textbf{e}, DRL-pALNS outperforms all three baselines, reducing the average objective relative to sALNS by $0.96\%$ on \textbf{c}, $3.38\%$ on \textbf{d}, and $4.11\%$ on \textbf{e}, for an overall reduction of $2.32\%$ and 63 outright wins. By contrast, standalone DRLH performs worse on medium-to-extra-large instances ($+2.42\%$ overall), showing the limits of applying a single learned policy across diverse instance scales without parallel search.

To conclude, we investigated a multi-compartment urban delivery problem and developed both exact and metaheuristic solution methods. While the statically strengthened MILP (viMILP) is the strongest exact approach on small instances, exact methods fail to solve large networks (\textbf{c}--\textbf{e}). At those scales, DRL-pALNS delivers the best solution quality, consistency, and wall-clock speed under equal CPU effort, making it well suited for practical large-scale delivery planning. Future research directions include incorporating richer route-structure features into the DRL state representation\textcolor{black}{, expanding policy training}, and extending the framework to related combinatorial routing problems.
}

\section*{Acknowledgments}
\blue{We would like to thank the Hasler Foundation for their support which facilitated the project development.}

\section*{Data and Code Availability}
\rev{The benchmark instances generated for this study, together with the instance-generation scripts, are available from the authors upon reasonable request.}

\end{spacing}

\bibliographystyle{abbrvnat}
\bibliography{references}

\newpage
\appendix
\section*{Appendix}
\label{appendix}

\section{Acceptance Criteria and Operator Selection Strategies} \label{appendix:sel_acc}

\blue{The three distinct selection strategies implemented in our solution approach are detailed below:}
\begin{enumerate}[label={(\texttt{S\arabic*})}]
    \item \textbf{Multi-armed bandit (MAB) Selector}: \rev{This selector implements a context-free $\epsilon_{\text{MAB}}$-greedy Multi-Armed Bandit policy using the MABWiser library \citep{mabwiser2021}. Each valid pair of destroy and repair operators is treated as an independent arm whose empirical average reward is updated after each iteration using the outcome score (new global best, improving, accepted, or rejected). At each iteration, with probability $\epsilon_{\text{MAB}}$ (set to $0.1$ in our experiments; see Table~\ref{tab:parameters}), the selector chooses a valid operator pair uniformly at random to maintain exploration; with probability $1 - \epsilon_{\text{MAB}}$, it exploits the arm with the highest estimated average reward (breaking ties randomly). As with the other bandit selector, an optional operator coupling matrix can restrict selection to compatible destroy--repair pairings.}

    \blue{By balancing random exploration of under-tested operator pairs with greedy exploitation of the highest-reward pairs observed so far, this $\epsilon_{\text{MAB}}$-greedy selector adapts operator choices to the instance at hand while providing a simple, low-overhead alternative to Roulette Wheel weighting.}

    \item \textbf{Roulette Wheel (RW)}: As previously explained, the Roulette Wheel scheme dynamically updates and selects operator weights as a convex combination of their current weight and the new score assigned based on solution outcomes. This approach aims to probabilistically favor operators with better historical performance, while still allowing exploration of other operators.

    \item \textbf{$\alpha$-UCB Bandit Scheme}: The $\alpha$-UCB (Upper Confidence Bound) bandit scheme is employed to adaptively select destroy-repair operator pairs during the search process. This approach, inspired by the work of \cite{hendel2021}, dynamically updates operator evaluations based on their historical performance.
    Let $\mathcal{A}$ represent the set of all feasible destroy-repair operator pairs. At iteration $t$, the action $a \in \mathcal{A}$ to be applied is selected by maximizing the $\alpha$-UCB criterion:
    \[
    a_t = \arg \max_{a \in \mathcal{A}} \left\{ \bar{r}_a(t-1) + \alpha \sqrt{\frac{\ln(1 + t)}{T_a(t-1)}} \right\},
    \]

    where $T_a(t-1)$ denotes the number of times action $a$ has been applied up to iteration $t-1$, and $\bar{r}_a(t-1)$ is the average reward of action $a$ over the same iterations. \rev{Following the standard UCB convention, actions not yet applied (i.e., with $T_a(t-1) = 0$) are treated as having an infinite exploration bonus and are therefore selected first.} The first term, $\bar{r}_a(t-1)$, promotes exploitation of actions with high historical rewards, while the second term, the exploration bonus, encourages the selection of less frequently used actions to avoid premature convergence. The parameter $\alpha \in [0,1]$ governs the balance between exploration and exploitation, with larger values favoring exploration.

    Initially, the average reward $\bar{r}_a(0)$ for each action $a \in \mathcal{A}$ is set to a default value of 1. The reward structure is based on a predefined list of scores, where each score corresponds to one of four outcomes: achieving a new global best solution, improving the current solution, accepting a candidate solution, or rejecting it. The $\alpha$-UCB scheme takes advantage of this feedback to iteratively refine the operator selection process.

    The scheme optionally incorporates an operator coupling matrix, which defines permissible pairings of destroy and repair operators. If coupling is enabled, an operator pair $(i,j)$ is only considered valid if destroy operator $i$ can be combined with repair operator $j$. This constraint ensures that the selection process adheres to problem-specific compatibility requirements.

\end{enumerate}

\blue{Additionally, the two acceptance strategies implemented in our solution approach are detailed below:}
\begin{enumerate}[label={(\texttt{A\arabic*})}]
    \item \textbf{Simulated Annealing (SA)}: As previously introduced, the SA scheme is a temperature-based acceptance mechanism that allows the algorithm to escape local optima during the initial stages of the search. As the temperature decreases, the algorithm transitions to a more exploitative phase, accepting only those solutions that yield significant improvements or minor degradations. We experimented with different temperature schedules, such as exponential decay, to fine-tune the performance.

    \item \textbf{Record-to-Record Travel (RRT)}: This acceptance strategy evaluates a candidate solution by comparing its objective value to that of a reference solution, typically the best or current solution. A candidate is accepted if the difference between its objective value and that of the reference solution is within a specified threshold, \( T \). This threshold is initialized to a starting value, \( T_{\text{start}} \), and is iteratively updated toward a final value, \( T_{\text{end}} \), using a step size \( \delta_{\text{RRT}} \). The update can follow a linear schedule, \( T \leftarrow \max(T_{\text{end}},\, T - \delta_{\text{RRT}}) \) at each iteration, or an exponential schedule, where \( T \) is multiplied by a decay factor. \rev{In our experiments, we use the linear schedule with \( T_{\text{start}} = 0.05 \cdot f(s^0) \), \( T_{\text{end}} = 0 \), and \( \delta_{\text{RRT}} = (T_{\text{start}} - T_{\text{end}})/1000 \) (see Table~\ref{tab:parameters}).} The choice between comparing the candidate to the best solution (default RRT) or the current solution (threshold accepting) is governed by a parameter that adjusts the acceptance criterion accordingly. By modulating the threshold over time, RRT balances exploration and exploitation, allowing for controlled acceptance of suboptimal solutions to escape local optima while progressively tightening acceptance criteria to converge towards optimal solutions. This method's adaptability makes it suitable for various optimization problems, including those addressed by ALNS frameworks \citep{dueck1993}.
\end{enumerate}

\newpage
\section{DRLH policy training details} \label{appendix:drlh_train}

Algorithm \ref{alg:drlns_train} summarizes the training procedure.

\begin{algorithm}[H]
\footnotesize
    \caption{DRLH policy training using PPO}
    \label{alg:drlns_train}
    \begin{algorithmic}[1] 
        \State \textbf{Input:} Training problem instances set \( \mathcal{I} \), number of episodes \( N_{episodes} \), steps per episode \( T_{steps} \), PPO hyperparameters (learning rate \( \eta \), clipping factor \( \epsilon_{\text{clip}} \), discount factor \( \gamma \), GAE parameter \( \lambda_{\text{GAE}} \), batch size \( B \), update epochs \( K \)).
        \State \textbf{Output:} Optimized policy parameters \( \theta^* \) defining \( \pi^* \).
        \State Initialize policy network parameters \( \theta \) (and value network parameters \( \psi \), if used) randomly.
        \For{episode \( e = 1 \) \textbf{to} \( N_{episodes} \)}
            \State Sample a problem instance \( I \in \mathcal{I} \). Initialize its state \( \mathcal{S}_0 \) and initial solution \( x_0 \).
            \State Initialize trajectory buffer \( \mathcal{D} \leftarrow \emptyset \).
            \State Set current solution \( x \leftarrow x_0 \), best solution found \( x^* \leftarrow x_0 \).
            \For{step \( t = 0 \) \textbf{to} \( T_{steps} - 1 \)}
                \State Sample action \( A_t \sim \pi_{\theta}(\cdot | \mathcal{S}_t) \). Let \( A_t = (a_{destroy}, a_{repair}) \).
                \State Apply operators \( a_{destroy}, a_{repair} \) to solution \( x \), obtaining candidate solution \( x' \).
                \State Calculate new objective \( f(x') \).
                \State Determine acceptance based on defined criteria (e.g., SA, threshold acceptance, simple improvement): \( \text{accepted} = \text{accept}(x', x, f(x'), f(x), t, \dots) \).
                \State Calculate reward \( R_t \) based on \( f(x') \), \( f(x) \), \( f(x^*) \), and acceptance status (as defined in the text).
                \State Update best solution if improved: If \( f(x') < f(x^*) \), set \( x^* \leftarrow x' \).
                \State Determine the next solution: If accepted, \( x_{next} \leftarrow x' \), else \( x_{next} \leftarrow x \).
                \State Construct the next state \( \mathcal{S}_{t+1} \) based on \( x_{next} \), \( f(x_{next}) \), \( t+1 \), history, etc.
                \State Store transition \( (\mathcal{S}_t, A_t, R_t, \mathcal{S}_{t+1}) \) and potentially value estimates \( V_\psi(\mathcal{S}_t) \) in buffer \( \mathcal{D} \).
                \State Update current solution and state: \( x \leftarrow x_{next} \), \( \mathcal{S}_t \leftarrow \mathcal{S}_{t+1} \).
            \EndFor
            \State Compute advantage estimates \( \hat{A}_t \) and value targets for all transitions \( (\mathcal{S}_t, A_t, R_t, \mathcal{S}_{t+1}) \) in \( \mathcal{D} \) (e.g., using GAE with the value function \( V_\psi \)).
            \State Let \( \theta_{old} \leftarrow \theta \).
            \For{update epoch \( k = 1 \) \textbf{to} \( K \)}
                \State For each mini-batch sampled from \( \mathcal{D} \):
                \State \hspace{\algorithmicindent} Update policy parameters \( \theta \) by maximizing the PPO clipped objective \( L^{CLIP}(\theta) \) using gradient ascent (e.g., Adam optimizer).
                \State \hspace{\algorithmicindent} Update value function parameters \( \psi \) by minimizing a loss function (e.g., mean squared error) on the value targets.
            \EndFor
        \EndFor
        \State Set \( \theta^* \leftarrow \theta \).
        \State \textbf{return} optimized parameters \( \theta^* \).
    \end{algorithmic}
\end{algorithm}

\end{document}